\documentclass[noams]{compositio}
\usepackage{lineno,hyperref}

\hypersetup{
	colorlinks = true,
	linkcolor = blue,
	anchorcolor = blue,
	citecolor = blue,
	filecolor = blue,
	urlcolor = blue
}
\usepackage{epsfig}  		
\usepackage{epic,eepic}
 \usepackage{color}
 \usepackage[all,arc]{xy}
\usepackage{mathrsfs}
\usepackage[normalem]{ulem}
\usepackage{amsmath,amssymb,enumerate,shellesc}
\usepackage{graphicx}
\usepackage{tikz}
\usetikzlibrary{arrows}
\newtheorem{theorem}{Theorem}[section]
\newtheorem{proposition}[theorem]{Proposition}
\newtheorem{lemma}[theorem]{Lemma}
\newtheorem{corollary}[theorem]{Corollary}

\newtheorem{prop}[theorem]{Proposition}
\theoremstyle{definition}

\newtheorem{example}[theorem]{Example}

\theoremstyle{remark}

\newtheorem{remark}[theorem]{Remark}

\newcommand{\C}{\mathbb{C}}
\newcommand{\N}{\mathbb{N}}

\newenvironment{myproof}{\par\noindent\emph{Proof.}}{\hfill$\blacksquare$\par}

\renewcommand{\contentsname}{Contents\\{\footnotesize\normalfont(A table
of contents should normally not be included)}}
\begin{document}

\title[Non-autonomous iterates]{On the non-autonomous affine perturbations of transcendental entire functions}
\author{Jiaxing Huang}
\email{hjxmath@szu.edu.cn}
\address{School of Mathematical Sciences, Shenzhen University, 518061, P. R. China}
\author{Xiao Yao}
\email{yaoxiao@nankai.edu.cn}
\address{School of Mathematical Sciences, Nankai University, P. R. China}
\thanks{The first author was supported by NSFC of China (No. 12201420 and 12231013) and NSF of Guangdong Province (No. 2026A1515010851), and the second author was supported by NSFC of China (No. 12371074).}

\begin{abstract}
In this paper, we develop a systematic Fatou--Julia theory for a class of non-autonomous dynamical systems generated by bounded affine perturbations of a fixed transcendental entire function. Using the Ahlfors theory of covering surfaces, we obtain geometric characterizations of the fibered Fatou and Julia sets. As a consequence, we establish fundamental properties of bounded orbit sets and escaping sets, including the abundance of bounded orbit points in the Julia set, thereby recovering several classical features of autonomous transcendental dynamics in the non-autonomous setting. As a further application, we develop non-autonomous analogues of Baker's theory and Zheng's large annuli theorem for multiply connected Fatou components. 
We also construct explicit examples showing that these phenomena are indeed realized within the class of bounded affine perturbations.
\end{abstract}

\maketitle

\section{Introduction and main results}

In recent years, increasing attention has been devoted to non-autonomous and random complex dynamics, where the map is allowed to vary from one iteration to the next.
It is known that the study of non-autonomous complex dynamical system originated from the paper by Forn\ae ss and Sibony \cite{FS91}. Since then, it has been developed by many researchers. Closely connected research directions mainly include:
\begin{itemize} 
\item the rational semi-group \cite{HM96, Sumi00, Sumi01, Sumi11, ASU25};
\item the non-autonomous and random dynamics of some special functions such as quadratic polynomials $z^2+c_n$ \cite{BBR99, Bru00, Bru01, GQL03, Wat24, LZ24} and exponential functions $\lambda_n\exp(z)$ \cite{UZ21, Lez21, BK}; 
\item dynamics of random polynomials \cite{Com03, Com06, Com13, ComS25} and random transcendental functions \cite{MU18, MUZ20} in general.
\item random iteration in hyperbolic domains \cite{AC22, BCMN04, BEFRS24, Brac08, KL064}.
\end{itemize}

In the literature on non-autonomous transcendental dynamics,
most existing work concerns Julia sets, escaping sets, hyperbolicity, Hausdorff dimension, or limit functions on Fatou components, whereas the structure of Fatou components themselves remains far less understood.

In autonomous polynomial dynamics, it is well known that there are no bounded multiply connected Fatou components. By contrast, in transcendental dynamics, multiply connected Fatou components exhibit particularly rich geometric and dynamical properties. For example, Baker \cite{Baker63, Baker75} proved that every multiply connected Fatou component of a transcendental entire function is wandering and bounded. Later, Bergweiler, Rippon and Stallard \cite{BRS} established a detailed description of the geometry of multiply connected wandering domains. Hence, the dynamics of multiply connected Fatou components is now well understood in the autonomous setting.

The situation can be quite different when the map is allowed to vary from one iteration to the next. A striking example is provided by Sumi's theory of post-critically bounded polynomial semigroups \cite{Sumi10}, where the semigroup itself may possess doubly connected Fatou components. Thus, non-autonomous dynamics is not merely a perturbative extension of autonomous dynamics; new topological phenomena may arise from the variation of the maps themselves.
This naturally leads to the question of what happens in the transcendental setting. Compared with polynomial dynamics, the iteration theory of transcendental entire functions involves additional difficulties arising from infinite degree and the non-compactness of the phase space. In this paper, we therefore focus on a restricted but natural class of non-autonomous systems obtained from bounded affine perturbations of a fixed transcendental entire function \(f\):
\begin{equation}\label{eqn:affine}
f_{\omega_k}(z)=\lambda_k f(z)+\mu_k.
\end{equation}
  
Although the perturbation is simple in form, this simplicity should not be misleading. Even in the autonomous setting, small affine or additive perturbations of a transcendental entire function may significantly change the global dynamics, for instance by creating or destroying attracting cycles, Baker domains, or wandering domains. In the non-autonomous setting, the additional parameter dependence of the maps may introduce further complexity, since the dynamics is governed not by a single map but by the cumulative effect of a varying sequence. This reflects the intrinsic sensitivity of transcendental dynamics under perturbation and motivates the study of which geometric and dynamical properties persist in non-autonomous transcendental dynamics. 

In polynomial semi-groups, post-critical boundedness provides a natural way to control the singular behavior of all generators. For transcendental entire functions, the corresponding objects are the finite singular values, namely critical and asymptotic values. If \(S(f)\) denotes the set of finite singular values of \(f\), then 
\(
S(f_{\omega_k})=\lambda_k S(f)+\mu_k.
\)
However, in a non-autonomous system, there is no single self-map and hence no single post-singular set attached to the dynamics. The singular data relevant to the compositions depends on how the one-step singular sets are transported through the subsequent maps so that it is hard to control uniformly. Therefore,
in the present paper, we do not attempt to develop such a general post-singular theory. Instead, our arguments are based on the Ahlfors island theory, maximum-modulus estimates, hyperbolic metric, etc.

Bounded affine perturbations provide a natural model in which the one-step
maps remain uniformly comparable to a fixed transcendental entire function,
while the compositions still depend on the full parameter sequence. This
uniform comparability allows us to work without imposing restrictions on
\(S(f)\).
Related studies have already appeared in previous work. For example, Atnip \cite{Atnip17} considered non-autonomous additive and affine perturbations of certain finite-order meromorphic functions, with assumptions controlling the singular behavior, and obtained dimension estimates for escaping and radial Julia sets. In a different direction, Astorg and Bianchi \cite{AB26} showed, in the context of non-autonomous parabolic implosion, that varying perturbations may lead to new limiting dynamical behavior. 
We also mention that the class \eqref{eqn:affine} appears naturally in certain recurrent neural networks as time-dependent affine transformations of a fixed nonlinear activation ($h_{k+1}=a_k\sigma(h_k)+b_k$), although the present paper focuses only on their complex dynamical aspects; see \cite{JiAn2025, Sorscher2023,  E2017}.

Motivated by these considerations, we investigate the extent to which classical structures from transcendental dynamics persist under bounded affine perturbations. In particular, we study some closely related objects in the non-autonomous setting: Fatou sets, Julia sets, escaping sets and so on.

We now introduce the non-autonomous framework and the fibered Fatou--Julia notation used throughout the paper. Let $V$ be a bounded set in $\mathbb{C}^2$ and $\mathcal{E}$ the family of all entire functions. Define a mapping
$\theta: V\rightarrow \mathcal{E}$, and for each $v\in V$, write
$f_{v}=\theta(v).$ Let $(\Omega, \sigma)$ be a parameter shift-invariant space in $V^{\N}$ equipped with a left shift map $\sigma:\Omega\to\Omega$ defined by $$\sigma((\omega_n)_{n=1}^{\infty}):=(\omega_n)_{n=2}^{\infty}, \quad \text{for}\ (\omega_n)_{n=1}^{\infty}\in\Omega.$$
For a given sequence $\omega:=(\omega_n)_{n=1}^{\infty}$, we denote the non-autonomous iterates $f_{\omega}^n$ by 
$$f_{\omega}^n:=f_{\omega_n}\circ\cdots\circ f_{\omega_1}.$$
The global dynamics can be formulated into a skew product $F:\Omega\times\C\to\Omega\times\C$ defined by, $$F(\omega, z):=(\sigma\omega, f_{\omega_1}(z)).$$ It follows that for all $n\in\N$, we have $$F^n(\omega,z)=(\sigma^n\omega, f_{\omega}^n(z)).$$ Thus, each sequence $\omega\in\Omega$ gives rise to a corresponding sequence of non-autonomous iterates $\{f_{\omega}^n\}_{n=1}^{\infty}$.

Now, for each $k\ge 0$, we define the \emph{$k$-th fibered Fatou set $\mathcal{F}(\{f_{\sigma^k\omega}^n\}_{n=1}^{\infty})$ } for the sequence $\{f_{\sigma^k\omega}^n\}_{n=1}^{\infty}$ of entire functions as 
$$\mathcal{F}(\{f_{\sigma^k\omega}^n\}_{n=1}^{\infty}):=\{z\in \C: \{f_{\sigma^k\omega}^n\}_{n=1}^{\infty}\ \mathrm{is\ a\ normal\ family\ on\ some\ neighbourhood\ of}\ z\},$$ and the \emph{$k$-th fibered Julia set $\mathcal{J}(\{f_{\sigma^k\omega}^n\}_{n=1}^{\infty})$} is simply the complement of the $k$-th fibered Fatou set $\C\setminus \mathcal{F}(\{f_{\sigma^k\omega}^n\}_{n=1}^{\infty})$. 

Then, it is not hard to establish the following weak invariance, which will be used repeatedly throughout this paper, even if not explicitly cited on every occasion. 

\begin{lemma}\label{lemma-mapping-property}
Let $f$ be an entire function.
Then for any $k, m\in \mathbb{N}$,
$$
f_{\sigma^m\omega}^k(\mathcal{F}(\{f_{\sigma^m\omega}^n\}_{n=1}^{\infty}))\subset 
\mathcal{F}(\{f_{\sigma^{k+m}\omega}^n\}_{n=1}^{\infty}),
\quad 
f_{\sigma^m\omega}^k(\mathcal{J}(\{f_{\sigma^m\omega}^n\}_{n=1}^{\infty}))\subset 
\mathcal{J}(\{f_{\sigma^{k+m}\omega}^n\}_{n=1}^{\infty}),
$$
and
$$
(f_{\sigma^m\omega}^k)^{-1}(\mathcal{F}(\{f_{\sigma^{k+m}\omega}^n\}_{n=1}^{\infty}))=
\mathcal{F}(\{f_{\sigma^m\omega}^n\}_{n=1}^{\infty}),
\quad 
(f_{\sigma^m\omega}^k)^{-1}(\mathcal{J}(\{f_{\sigma^{k+m}\omega}^n\}_{n=1}^{\infty}))= 
\mathcal{J}(\{f_{\sigma^m\omega}^n\}_{n=1}^{\infty}).$$
\end{lemma}
\begin{remark}
The proof of Lemma \ref{lemma-mapping-property} follows directly from the definition, and we leave the details to the Appendix.  
Unlike the autonomous case, the sets $\mathcal{F}(\{f_{\sigma^{m}\omega}^n\}_{n=1}^{\infty})$  and $\mathcal{F}(\{f_{\sigma^{k+m}\omega}^n\}_{n=1}^{\infty}) $ belong to different fibers. Thus, the inclusions in Lemma \ref{lemma-mapping-property} should not be interpreted as complete invariance of a single Fatou set. Rather, they express fiber-wise weak invariance along the skew product. In particular, if $U$ is a Fatou component in the $m$-th fiber, then $f_{\sigma^m\omega}^k(U)$ is contained in a Fatou component of the $(m+k)$-th fiber, but equality does not hold in general.
\end{remark}

While many important and powerful tools in classical iteration theory are no longer directly applicable in the non-autonomous setting, the fundamental insights they provide remain highly influential and some meaningful progress can still be achieved by adapting and extending classical results in this broader framework.
For details of the general theory of iterations of entire functions, readers may consult the survey articles \cite{Berg93, Sch10, BR2025} and the lecture note \cite{Bishop}. 

To the best of our knowledge, many fundamental aspects of the non-autonomous iteration of transcendental entire functions remain largely unexplored, even for the relatively structured class of affine perturbations considered here.
The main objective of this paper fall into three interconnected parts.
\begin{itemize}
\item First, we establish new characterizations of fibered Fatou set and Julia set using the spherical area growth and some covering properties. These results provide a geometric description of Julia sets in the absence of periodic points and expansion mechanisms available in autonomous dynamics.

\item Second, we investigate escaping sets and their relationship with Julia sets in the non-autonomous setting.

\item Third, we study the geometry of multiply connected Fatou components. Building on the preceding characterization results, we develop non-autonomous analogues of Baker's theory and Zheng's large annuli theorem.
\end{itemize}

A sequence
\(        \omega=(\omega_n)_{n=1}^{\infty}
        =(\lambda_n,\mu_n)_{n=1}^{\infty}
        \in(\mathbb C^*\times\mathbb C)^{\infty}
\)
is called \emph{\(C\)-bounded} if \(1/C<|\lambda_n|<C\) and
\(|\mu_n|<C\) for every \(n\geq1\). Unless otherwise stated, \(f\) always
denotes a transcendental entire function and \(\omega\) a \(C\)-bounded
sequence.

\subsection{Overview of the main results}
\paragraph{\bf Characterizations of Fatou set and Julia set.}
In the classical Fatou-Julia theory, one foundational result states that 
the Julia set $\mathcal{J}(f)$ coincides with the closure of all repelling periodic points, which was established by Fatou \cite{Fatou1920} and Julia \cite{Julia1918} for rational functions,
and extended by Baker \cite{Baker68} to transcendental entire functions.
This implies the global expansion property on the Julia set in some sense, which has profoundly influenced the theory of autonomous complex dynamics. 
In contrast, considerably less is known in the non-autonomous transcendental setting. This motivates the search for alternative geometric criteria that remain effective when the governing map varies with time.

In the theory of quasi-regular and quasi-meromorphic dynamics, the Ahlfors theory of covering surfaces has proved to be a powerful tool for studying Julia sets. Motivated by the work of Sun and Yang \cite{SunY99,SunY00,SunY01} and its subsequent developments \cite{YSX15,BYZ18}, we adapt Ahlfors' islands theorem to the present non-autonomous setting. This allows us to obtain geometric characterizations of fibered Fatou set and Julia set in terms of the spherical area growth and covering properties.

\begin{theorem}\label{thm-combined}
Let \(f\) be a non-constant and non-linear entire function.  Then, for each $m\in\N$

\begin{itemize}
    \item[(a)] $z\in\mathcal{F}(\{f_{\sigma^m\omega}^n\}_{n=1}^{\infty})$ if and only if there exists some neighbourhood $U$ of $z$ such that 
$$\sup_{n} S(f_{\sigma^m\omega}^n,U)<\infty,$$ 
\item[(b)] $z\in\mathcal{J}(\{f_{\sigma^m\omega}^n\}_{n=1}^{\infty})$ if and only if for any neighbourhood $U$ of $z$, we have 
\begin{equation}\label{enq101}
\lim_{n\to\infty}\frac{1}{n}\log S(f_{\sigma^m\omega}^n,U)=\begin{cases} 
\log d, & \text{if } f\ \text{is a polynomial with degree}\ d\ge 2 \\ 
\infty, & \text{if } f\ \text{is transcendental} 
\end{cases},
\end{equation}
\end{itemize}
where $$S(f_{\sigma^m\omega}^n,U):=\dfrac{1}{\pi}\iint_U((f_{\sigma^m\omega}^n)^{\sharp}(z))^2dxdy,$$ and $(f_{\sigma^m\omega}^n)^{\sharp}:=\dfrac{|(f_{\sigma^m\omega}^n)'|}{1+|f_{\sigma^m\omega}^n|^2}$ is the spherical derivative.
\end{theorem}

As a consequence, the following is immediate, and we omit the proof.
\begin{corollary}\label{cor-subsequence}
   For any transcendental entire function $f$, 
$z\in\mathcal{J}(\{f_{\omega}^n\}_{n=1}^{\infty})$ if and only if 
$z\in\mathcal{J}(\{f_{\omega}^{n_k}\}_{k=1}^{\infty})$, for any subsequence $\{n_{k}\}_{k=1}^{\infty}$.
\end{corollary}
By Corollary \ref{cor-subsequence}, we can describe a property of the Julia set $\mathcal{J}(\{f_{\omega}^n\}_{n=1}^{\infty})$.

\begin{theorem}\label{thm-interior}
 Suppose that $\mathcal{F}(\{f_{\omega}^n\}_{n=1}^{\infty})$ has no escaping Fatou component and $f$ has no finite asymptotic value. Then, either $\mathcal{J}(\{f_{\omega}^n\}_{n=1}^{\infty})=\mathbb{C}$ or
$\mathcal{J}(\{f_{\omega}^n\}_{n=1}^{\infty})$ has empty interior. 
\end{theorem}

\paragraph{\bf Escaping sets and Julia sets.}
Another important characterization of the Julia set for transcendental entire functions emerged from Eremenko's pioneering study of the escaping set (see \cite{Erem89}).
This set plays a fundamental role in complex dynamical systems due to its deep connections with both the Fatou set and Julia set. Key properties include:
\begin{itemize}
    \item Eremenko's foundational results \cite{Erem89} for a transcendental entire function $f$: $$I(f)\neq\emptyset\ (\text{implying}\ \mathcal{J}(f)\neq\emptyset),\quad I(f)\cap\mathcal{J}(f)\neq\emptyset,\quad \mathcal{J}(f)=\partial I(f),$$ and all components of $\overline{I(f)}$ are unbounded;
    \item For entire functions in the Eremenko-Lyubich class \cite{EL92}:  $$I(f)\subset\mathcal{J}(f), \text{and\  consequently}\ \overline{I(f)}=\mathcal{J}(f).$$
\end{itemize}
A substantial amount of research on $I(f)$ has been motivated by Eremenko's conjecture—that all components of $I(f)$ are unbounded—and its stronger version, which asserts that $I(f) \cup \{\infty\}$ is path-connected. Although counterexamples to both conjectures exist, they hold for large classes of functions (see \cite{MRW25, RRRS11} and the recent survey \cite{BR2025}). In particular, Rottenfusser et al. \cite{RRRS11} established that the stronger Eremenko conjecture holds for entire functions of finite order in the Eremenko-Lyubich class. Moreover, the authors noted that their results also extend to the setting of “random iteration”  
by defining the escaping set 
$$
\mathcal{I}(\{F_n\}_{n=1}^{\infty})=\{z: \lim_{n\rightarrow\infty}F_n(z)=\infty\}
$$
for a sequence $(f_0, f_1,f_2,\cdots)$ where the $f_i$ are entire functions of finite order chosen from some subset of the Eremenko-Lyubich class satisfying certain geometric conditions and $F_n=f_n\circ \dots \circ f_1$.

Therefore, motivated by \cite{RRRS11}, one aim of this paper is to investigate properties of the \emph{escaping set} in the non-autonomous context, which we define as:
$$ I(\{f_{\omega}^n\}_{n=1}^{\infty}):=\{z: f_{\omega}^n(z)\rightarrow\infty\ \text{as}\ n\to\infty\},$$ in the non-autonomous context beyond the Eremenko-Lyubich class.
Analogously, we establish the following basic properties of the escaping set. The results in this direction require the additional technical assumption
\(
\displaystyle\inf_{n\ge1}\Re\lambda_n>\frac12.
\)
This assumption is introduced because it is required in the proof of a key result appearing later (Theorem \ref{thm-bounded-orbit}), on which the subsequent development also depends. It would be interesting to consider whether this assumption can be removed.
\begin{theorem}\label{thm:escaping}
 Let $f$ be a transcendental entire function and $\omega=(\omega_n)_{n=1}^{\infty}$ be a $C$-bounded sequence with $\displaystyle\inf_n\Re\lambda_n>\frac12$. Then 
  $ I(\{f_{\omega}^n\}_{n=1}^{\infty})\neq\emptyset$ and $\mathcal{J}(\{f_{\omega}^n\}_{n=1}^{\infty})=\partial I(\{f_{\omega}^n\}_{n=1}^{\infty}).$
\end{theorem}

\begin{theorem}\label{col-escape-unbounded} Under the same assumption of Theorem \ref{thm:escaping}, 
    the closure $\overline{I(\{f_{\omega}^n\}_{n=1}^{\infty})}$ of $I(\{f_{\omega}^n\}_{n=1}^{\infty})$ has no bounded component. 
\end{theorem}

\paragraph{\bf Multiply connected Fatou components via bounded orbits.}

Among the various types of Fatou components, multiply connected components have played an important role in autonomous transcendental dynamics. Indeed, the work of Baker \cite{Baker63, Baker68, Baker75, Baker76, Baker84}, Bergweiler, Rippon, Stallard \cite{BRS, RiS12}, and Zheng \cite{Zheng06} yields a detailed picture of many aspects of their topology and geometry. 

In the classical transcendental dynamics, $\mathcal{J}(f)\bigcup\{\infty\}$ is of significant interest since Baker's foundational work on multiply connected Fatou components. 
This work has profoundly influenced the study of various topological properties of the Julia set, such as its Hausdorff dimension and its uniform perfectness. An important development in this direction is the large annuli theorems by Zheng \cite{Zheng06} and by Bergweiler, Rippon and Stallard \cite{BRS}. In this paper, we only focus on the following non-autonomous version of Zheng's large annuli theorem \cite{Zheng06}, which is another key application of the characterization of the Julia set in Theorem \ref{thm-combined}.  
In fact, we also develop a non-autonomous analogue of Baker's theory and present preliminary results in Section \ref{sect-baker-theory}.

We write $A(a;r,R)$  for the round annuli defined as $A(a;r, R):=\{z: r<|z-a|< R\}$. 
\begin{theorem}\label{thm-Zheng-annuli}
Let $\omega=(\omega_n)_{n=1}^{\infty}$ be a $C$-bounded sequence with $\displaystyle\inf_n\Re\lambda_n>\frac12$. Assume that $U$ is a multiply connected Fatou component of $\mathcal{F}(\{f_{\omega}^m\}_{m=1}^{\infty})$, and $U_n\subset\mathcal{F}(\{f_{\sigma^n\omega}^m\}_{m=1}^{\infty})$ is the $n$-th fibered Fatou component containing $f_{\omega}^n(U)$. 
Then, for sufficiently large $n\in\N$, 
$$U_n\supset A(0; r_n, R_n), $$ where $r_n\to\infty, R_n\to\infty $ and $R_n/r_n\to\infty$ as $n\to\infty$.
\end{theorem}

Inspired by Zheng's result \cite[Corollary 5]{Zheng06}, we now derive an application of Theorem \ref{thm-Zheng-annuli} on the non-existence of multiply connected Fatou components, which extends Zheng's result to the non-autonomous setting.
\begin{corollary}\label{cor-zheng-non}
Assume the hypothesis of Theorem \ref{thm-Zheng-annuli}. If
$$
\liminf_{r\rightarrow\infty}\frac{\log M(2r, f)}{\log M(r, f)}>1,
$$ where $M(r, f)=\displaystyle\max_{|z|=r}|f(z)|.$
Then, $\mathcal{F}(\{f_{\omega}^n\}_{n=1}^{\infty})$ has no multiply connected component. 
\end{corollary}

\begin{remark}The corollary above gives a sufficient condition for the non-existence of multiply connected Fatou components. It is therefore natural to ask whether such components can actually occur in the present non-autonomous affine setting. We show in Section \ref{sec:6} that the answer is affirmative. More precisely, we construct a transcendental entire function \(f\) and a uniformly bounded sequence of additive perturbations
\[
f_{\omega_n}(z)=f(z)+\mu_n
\]
for which the associated non-autonomous system admits multiply connected Fatou components, where $\omega_n=(1, \mu_n)$. Thus the large-annuli phenomenon described above applies to Fatou components which actually occur within the class of bounded affine perturbations.
\end{remark}

As previously mentioned, the classical notion of periodicity becomes ill-defined in our non-autonomous setting due to the variation of the iterated function at each step. However, it is known that repelling periodic points play a significant role in classical autonomous dynamics due to its simple recurrence and strong expansion property. 
This naturally raises the question of whether there exist other dynamical objects that can partially fulfill a similar role in the non-autonomous setting.
Therefore, we introduce the set $\mathcal{K}(\{f_{\omega}^n\}_{n=1}^{\infty})$ of points with bounded orbits, 
defined as:
$$\mathcal{K}(\{f_{\omega}^n\}_{n=1}^{\infty}):=\{z\in\C: \sup_{n\in\N}|f_{\omega}^n(z)|<\infty\}.$$
One of our main observations is that bounded orbit points occur abundantly in the Julia set. Furthermore, using the Ahlfors theory of covering surfaces \cite{Ahlfors35} for entire functions (see Lemma \ref{lem-Ahl-5}), we construct special orbits exhibiting strong expansion together with weak recurrence properties (see Proposition \ref{prop-ahlfors-covering-surface}).
These properties allow us to recover several geometric features of autonomous transcendental dynamics and play a key role in the proofs of our main results.

\begin{theorem}\label{thm-bounded-orbit}
    Let  $\omega=(\omega_n)_{n=1}^{\infty}$ be a $C$-bounded sequence with $\displaystyle\inf_n\Re\lambda_n>\frac12$. Then
    the set $\mathcal{K}(\{f_{\omega}^n\}_{n=1}^{\infty})$ of points with bounded orbits is non-empty and dense in the Julia set $\mathcal{J} (\{f_{\omega}^n\}_{n=1}^{\infty})$, that is, 
    \begin{itemize}
        \item[(a)] $\mathcal{K}(\{f_{\omega}^n\}_{n=1}^{\infty})\neq\emptyset$;
        \item[(b)] $\overline{\mathcal{K}(\{f_{\omega}^n\}_{n=1}^{\infty}) \cap \mathcal{J} (\{f_{\omega}^n\}_{n=1}^{\infty}) }=  \mathcal{J} (\{f_{\omega}^n\}_{n=1}^{\infty})$.
    \end{itemize}
\end{theorem}

 It is noteworthy that the Ahlfors theory of covering surfaces continues to have significant applications in complex dynamics, both in one dimension \cite{Berg00} and in higher dimensions \cite{BLS, ABFP}.
 
The non-emptiness of $\mathcal{K}(\{f_{\omega}^n\}_{n=1}^{\infty})$ (Theorem \ref{thm-bounded-orbit}) and $I(\{f_{\omega}^n\}_{n=1}^{\infty})$ (Theorem \ref{thm:escaping}) immediately implies $\mathcal{J}(\{f_{\omega}^n\}_{n=1}^{\infty}) \neq \emptyset$ for any transcendental entire function $f$ and $C$-bounded sequence $\omega=(\omega_n)_{n=1}^{\infty}$ with $\inf\limits_{n}\Re\lambda_n>\frac12$. 
For general iterations of rational functions, the non-emptiness was already established by Brück and Büger \cite[Theorem 2.1]{BB03}. Combining these results, we obtain the following.
\begin{corollary}\label{cor-Julia}
    Let $f$ be a non-linear entire function, and $\omega=(\omega_n)_{n=1}^{\infty}$ be a $C$-bounded sequence with $\displaystyle\inf_n\Re\lambda_n>\frac12$. Then 
    $$\mathcal{J}(\{f_{\omega}^n\}_{n=1}^{\infty})\neq\emptyset.$$
\end{corollary}

In Corollary \ref{cor-Julia}, the assumption on the boundedness of the sequence $\omega$ is necessary.
\begin{example}\label{example}
Let $f$ be a transcendental entire function. Then there exists a sequence
$\omega=(\omega_n)_{n=1}^{\infty}=(1,\mu_n)_{n=1}^{\infty}$ with $\lim\limits_{n\rightarrow\infty}\mu_n=\infty$ such that
$$\mathcal{F}(\{f_{\omega}^n\}_{n=1}^{\infty})=\mathbb{C}.$$ 
\end{example}

\subsection{Organization of the paper}
To conclude this introduction, we briefly describe the organization of the paper.

Section \ref{sec2} is devoted to the characterization of fibered Fatou set and Julia set. We prove Theorem \ref{thm-combined} and Theorem \ref{thm-interior}, which provide geometric characterizations of Julia sets in terms of the spherical area growth and covering properties. The section also develops several covering results near Julia points and along Julia directions, and establishes the existence of a non-autonomous analogue of fast escaping points.

Sections \ref{sec3} and \ref{sec4} investigate bounded orbit sets, escaping sets, and their connections with Julia sets. In Section \ref{sec3}, we use Ahlfors' three islands theorem to   prove Theorem \ref{thm-bounded-orbit}. 
Section \ref{sec4} studies the non-autonomous fast escaping set
$A(\{f_\omega^n\}_{n=1}^\infty)$ and establishes Theorem \ref{thm:escaping}.
We also discuss the comparison condition (see \eqref{eq:SG}), which is used to recover
the one-level propagation property  for fast escaping points, and show
that it is automatically satisfied when the base function is log-regular. 
The proof of Theorem \ref{col-escape-unbounded} is deferred to Section \ref{sect-baker-theory}, where it follows from the fact that every multiply connected Fatou component is escaping.

Section \ref{sect-baker-theory} is devoted to the geometry of multiply connected Fatou components. After establishing several preliminary results that may be viewed as non-autonomous analogues of classical theorems, we prove Theorem \ref{thm-Zheng-annuli} and Corollary \ref{cor-zheng-non}.

Section \ref{sec:6} provides an explicit  example of multiply connected Fatou components in the non-autonomous affine setting. This example shows that the phenomena studied in Section \ref{sect-baker-theory} can actually be realized.

Finally, the appendix contains several auxiliary proofs, including the weak invariance of fibered Fatou set and Julia set and an independent construction of escaping points based on ideas originating in the work of Eremenko \cite{Erem89} and Rippon--Stallard \cite{RiS12}.

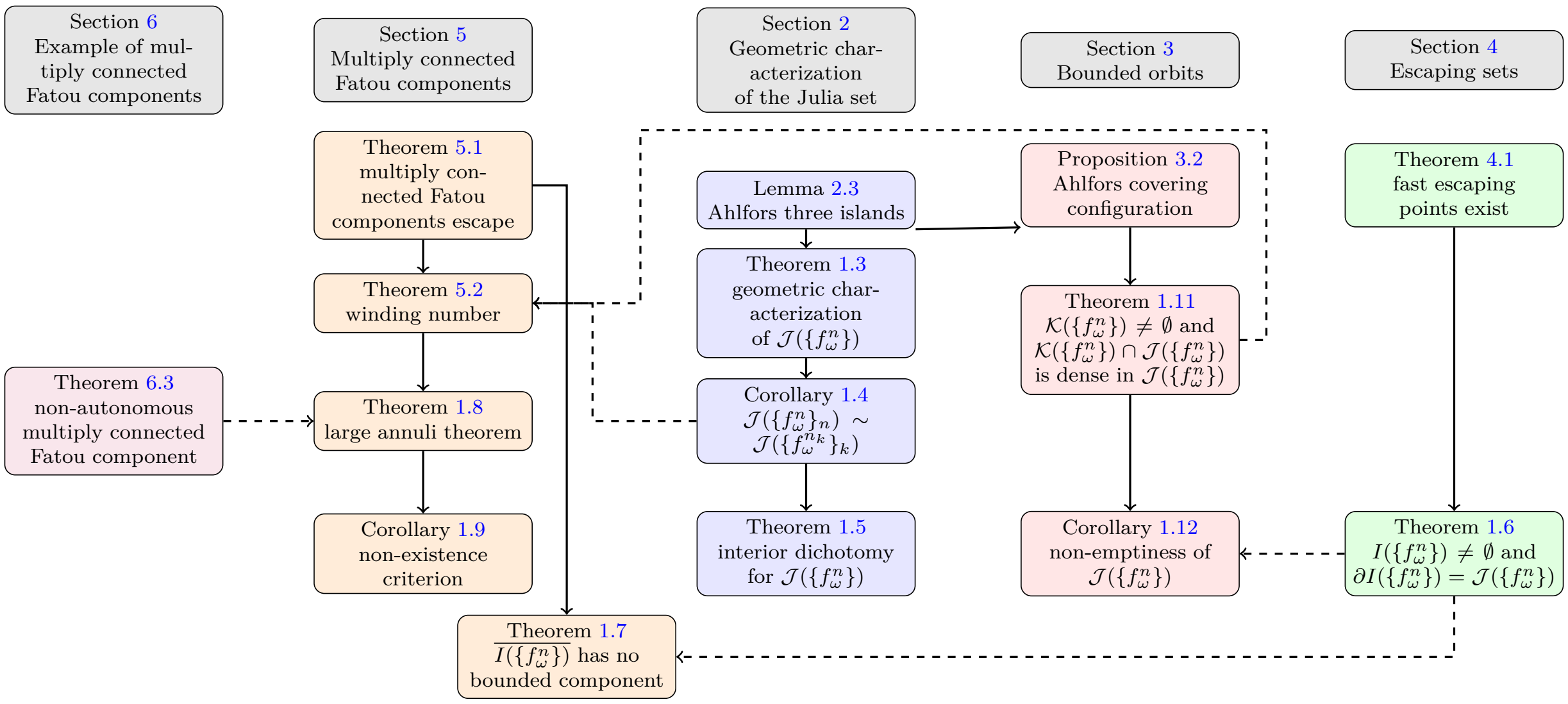
\begin{figure}[htbp]
\centering
\resizebox{\linewidth}{!}{%
\begin{tikzpicture}[x=1cm,y=1cm]

\tikzset{
head/.style={
    draw,
    rectangle,
    rounded corners,
    align=center,
    text width=2.75cm,
    minimum height=0.65cm,
    font=\scriptsize,
    inner sep=3pt,
    fill=gray!20
},
purplebox/.style={
    draw,
    rectangle,
    rounded corners,
    align=center,
    text width=2.75cm,
    minimum height=0.78cm,
    font=\scriptsize,
    inner sep=3pt,
    fill=purple!10
},
orangebox/.style={
    draw,
    rectangle,
    rounded corners,
    align=center,
    text width=2.75cm,
    minimum height=0.78cm,
    font=\scriptsize,
    inner sep=3pt,
    fill=orange!15
},
bluebox/.style={
    draw,
    rectangle,
    rounded corners,
    align=center,
    text width=2.75cm,
    minimum height=0.78cm,
    font=\scriptsize,
    inner sep=3pt,
    fill=blue!10
},
redbox/.style={
    draw,
    rectangle,
    rounded corners,
    align=center,
    text width=2.75cm,
    minimum height=0.78cm,
    font=\scriptsize,
    inner sep=3pt,
    fill=red!10
},
greenbox/.style={
    draw,
    rectangle,
    rounded corners,
    align=center,
    text width=2.75cm,
    minimum height=0.78cm,
    font=\scriptsize,
    inner sep=3pt,
    fill=green!12
}
}

\node[head] at (0,0.9)
{Section \ref{sec:6}\\
Example of multiply connected\\
Fatou components};

\node[head] at (4.2,0.9)
{Section \ref{sect-baker-theory}\\
Multiply connected\\
Fatou components};

\node[head] at (9.4,0.9)
{Section \ref{sec2}\\
Geometric characterization\\
of the Julia set};

\node[head] at (13.8,0.9)
{Section \ref{sec3}\\
Bounded orbits};

\node[head] at (18.2,0.9)
{Section \ref{sec4}\\
Escaping sets};

\node[purplebox] (T68) at (0,-4.0)
{Theorem \ref{thm:baker}\\
non-autonomous multiply connected\\
Fatou component};

\node[orangebox] (T51) at (4.2,-0.8)
{Theorem \ref{thm-annli}\\
multiply connected Fatou\\
components escape};

\node[orangebox] (T52) at (4.2,-2.4)
{Theorem \ref{thm-winding-number}\\
winding number};

\node[orangebox] (T18) at (4.2,-4.0)
{Theorem \ref{thm-Zheng-annuli}\\
large annuli theorem};

\node[orangebox] (C19) at (4.2,-5.8)
{Corollary \ref{cor-zheng-non}\\
non-existence criterion};

\node[orangebox] (T17) at (6.15,-7.2)
{Theorem \ref{col-escape-unbounded}\\
$\overline{I(\{f_{\omega}^n\})}$ has no\\
bounded component};

\node[bluebox] (L23) at (9.4,-1.0)
{Lemma \ref{lem-Ahl-5}\\
Ahlfors three islands};

\node[bluebox] (T13) at (9.4,-2.4)
{Theorem \ref{thm-combined}\\
geometric characterization\\
of $\mathcal{J}(\{f_{\omega}^n\})$};

\node[bluebox] (C14) at (9.4,-4.0)
{Corollary \ref{cor-subsequence}\\
$\mathcal{J}(\{f_{\omega}^{n}\}_n)\sim\mathcal{J}(\{f_{\omega}^{n_k}\}_k)$};

\node[bluebox] (T15) at (9.4,-5.8)
{Theorem \ref{thm-interior}\\
interior dichotomy\\
for $\mathcal{J}(\{f_{\omega}^n\})$};

\node[redbox] (P32) at (13.8,-0.8)
{Proposition \ref{prop-ahlfors-covering-surface}\\
Ahlfors covering configuration};

\node[redbox] (T111) at (13.8,-2.9)
{Theorem \ref{thm-bounded-orbit}\\
$\mathcal{K}(\{f_{\omega}^n\})\neq\emptyset$ and\\
$\mathcal{K}(\{f_{\omega}^n\})
\cap\mathcal{J}(\{f_{\omega}^n\})$\\
is dense in $\mathcal{J}(\{f_{\omega}^n\})$};

\node[redbox] (C112) at (13.8,-5.8)
{Corollary \ref{cor-Julia}\\
non-emptiness of\\
$\mathcal{J}(\{f_{\omega}^n\})$};


\node[greenbox] (T41) at (18.2,-0.8)
{Theorem \ref{thm-fast-escaping-nonempty}\\
fast escaping points exist};

\node[greenbox] (T16) at (18.2,-5.8)
{Theorem \ref{thm:escaping}\\
$I(\{f_{\omega}^n\})\neq\emptyset$ and\\
$\partial I(\{f_{\omega}^n\})
=\mathcal{J}(\{f_{\omega}^n\})$};


\draw[->,thick] (T51) -- (T52);
\draw[->,thick] (T52) -- (T18);
\draw[->,thick] (T18) -- (C19);

\draw[->,thick]
(T51.east) --
(6.15,-0.8) --
(T17.north);

\draw[->,thick] (L23) -- (T13);
\draw[->,thick] (T13) -- (C14);
\draw[->,thick] (C14) -- (T15);

\draw[->,thick] (P32) -- (T111);
\draw[->,thick] (T111) -- (C112);

\draw[->,thick] (T41) -- (T16);


\draw[->,thick,dashed]
(T68.east) -- (T18.west);

\draw[->,thick]
(L23.south east) -- (P32.south west);

\draw[->,thick,dashed]
(C14.west)
-- (6.50, -4.0)
-- (6.50, -2.4)
-- (T52.east);

\draw[->,thick,dashed]
(T111.east)
-- (15.65,-2.9)
-- (15.65,-0.05)
-- (7.15,-0.05)
-- (7.15,-2.4)
-- (T52.east);


\draw[->,thick,dashed]
(T16.west) -- (C112.east);

\draw[->,thick,dashed]
(T16.south) --
(18.2,-7.2) --
(T17.east);

\node[
    align=center,
    font=\scriptsize,
    text width=15cm
] at (9.1,-8.45)
{Solid arrows indicate the principal line of argument inside each
section. Dashed arrows indicate dependencies between results belonging
to different sections.};

\end{tikzpicture}%
}
\caption{A thematic road-map of the paper.}
\label{fig:roadmap-main}
\end{figure}

For the convenience of the reader, we include in Figure~\ref{fig:roadmap-main}
a schematic diagram illustrating the logical structure of the paper.
The diagram is organized thematically rather than according to the order of presentation.
\paragraph{\bf Acknowledgment.}
We would like to thank Feng Rong for his nice talk at the 2024 Nanjing Workshop on Complex Dynamics and Teichm\"uller Space, which first drew our attention to the topic studied in this paper and inspired the present work.
We are sincerely grateful to Walter Bergweiler, Jianming Chang, Guizhen Cui, Hiroki Sumi, Chunlin Wu, and Jian-Hua Zheng for many valuable discussions and helpful suggestions. In particular, we would like to express our special gratitude to Guizhen Cui for suggesting further applications of Theorem \ref{thm-combined} and for pointing out the potential relevance of Theorem \ref{thm-Zheng-annuli} to the study of Fatou set and Julia set.
We also thank the anonymous referee for the careful reading of the manuscript and for valuable suggestions that substantially improved its clarity and readability.

\paragraph{\bf Declaration on AI Use and AI-Assisted Developments.}
This project was initiated in 2024, following a talk given by Prof. Feng Rong at the 2024 Nanjing Workshop on Complex Dynamics and Teichmüller Space, which inspired us to investigate the non-autonomous dynamics of transcendental entire functions. The first complete draft of the manuscript was finished in September 2025. Following its initial submission, we received referee comments and revised the manuscript accordingly. The present version of the manuscript was completed and submitted in July 2026. No generative AI tools were used in the preparation of this manuscript, except for some language editing, assistance with the preparation of Figure \ref{fig:roadmap-main}, and suggestions for simplifying some of the proofs. All mathematical results and proofs were obtained independently by the authors.

In view of the rapid development of artificial intelligence, we have subsequently explored the ideas and results of this paper through extensive interactions with ChatGPT (Astra 6.3). These interactions have led to substantial progress in weakening several hypotheses and extending some of the main results of the present paper. In particular, these AI-assisted investigations suggest that the assumption that the maps have no finite asymptotic values in Theorem \ref{thm-interior} can be removed. They have also led to the construction of a rather intricate example showing that the no-escaping assumption is essential. Furthermore, both the condition
$$\displaystyle\inf_n\Re\lambda_n>\frac12$$
in the existence and density results for bounded orbits and the growth condition (FG) in the results concerning the intersection of the escaping set and the Julia set appear to be removable. Further developments include an approach to establishing a non-autonomous analogue of the theory of multiply connected wandering domains developed by Bergweiler, Rippon, and Stallard, as well as extending the study of fractal dimensions to the corresponding dynamically defined sets. In addition to these extensions, the AI-assisted investigations have provided new insights into several existing proofs, suggesting ways to simplify and streamline the original arguments.

More broadly, although many classical results in transcendental dynamics might at first appear to extend naturally to the non-autonomous setting, such extensions, as the present paper illustrates, are often far from straightforward and require new ideas and nontrivial technical arguments. We hope that this work will stimulate further research in this direction. With this in mind, and given the scope of the subsequent developments, we have chosen to make the version completed in July 2026 publicly available in its original form, while continuing to investigate new ideas and refine the original arguments in light of the suggestions arising from our interactions with AI. We look forward to presenting these further developments in subsequent work.

\section{The geometric characterization of the Julia set}\label{sec2}
In this section, we prove Theorem \ref{thm-combined} according to whether $f$ is polynomial or transcendental. These two cases are treated separately in two subsections for clarity.
\subsection{The Julia set for polynomials}
The polynomial case is straightforward, as it follows directly from an application of Marty’s criterion.

\begin{proof}[Proof of Theorem \ref{thm-combined}]
If $z\in\mathcal{F}(\{f_{\omega}^n\}_{n=1}^{\infty})$, then by Marty's criterion, there exists a neighbourhood $U$ of $z$ such that
$$\sup_{n} S(f_{\omega}^n,U)<\infty.$$
Now, suppose $z\in\mathcal{J}(\{f_{\omega}^n\}_{n=1}^{\infty})$, and
let $U$ be a neighbourhood of $z$, we first show that the characterization (\ref{enq101}) holds when $\mathcal{J}(\{f_{\omega}^n\}_{n=1}^{\infty})\subsetneq U$.

In this case, there exists an open set $V$ such that $$\mathcal{J}(\{f_{\omega}^n\}_{n=1}^{\infty})\subsetneq\overline{V}\subset U,$$ and the sequence $(f_{\omega}^n)_{n=1}^{\infty}$ is normal on $\hat{\mathbb{C}}\setminus\overline{V}$. By  Marty's criterion, there exists $M>0$ such that $$\sup_{z\in\hat{\mathbb{C}}\setminus U}(1+|z|^2)(f_{\omega}^n)^{\sharp}(z)\leq M,$$ and hence 
$$S(f_{\omega}^n, \hat{\mathbb{C}}\setminus U)\leq\dfrac{1}{\pi}\int_{\hat{\mathbb{C}}\setminus U}\frac{M^2}{(1+|z|^2)^2}dxdy\leq M^2.$$
Since 
$$
d^n=S(f_{\omega}^n, \hat{\mathbb{C}})=S(f_{\omega}^n, U)+S(f_{\omega}^n, \hat{\mathbb{C}}\setminus U),
$$ it follows that 
$$d^n-M^2\leq S(f_{\omega}^n, U)\leq d^n,$$ which establishes (\ref{enq101}).

Now, for any neighbourhood $U$ of $z$, by \cite[Theorem 2]{Burger}, there exists $n_0\in\mathbb{N}$ such that for all $k\geq n_0$
$$f_{\omega}^k(U)\supset \mathcal{J}(\{f_{\sigma^k\omega}^n\}_{n=1}^{\infty}).$$
Repeating the previous argument, we obtain 
$$\lim_{n\to\infty}\frac{\log S(f_{\sigma^k\omega}^n, f_{\omega}^k(U))}{n}=\log d,\ \text{for}\ k\geq n_0.$$
Note that $$S(f_{\omega}^{n+k}, U)\geq S(f_{\sigma^k\omega}^n, f_{\omega}^k(U)),$$ and therefore
$$\lim_{n\to\infty}\frac{\log S(f_{\omega}^n, U)}{n}=\lim_{n\to\infty}\frac{\log S(f_{\omega}^{n+k}, U)}{n}=\log d.$$
This completes the proof.
\end{proof}

\subsection{The Julia set for transcendental entire functions}

The proof of Theorem \ref{thm-combined} for the case of transcendental entire functions is more involved and requires several preliminary definitions and covering results.

Let $f$ be a transcendental entire function. A ray $\arg z=\theta$ is said to be a \emph{Julia direction} for $f$ if, for any $\varepsilon>0$,
the function $f$ takes every value in 
$$
\Omega_{\varepsilon}(\theta)
=\{w\in \mathbb{C}: |\arg w-\theta|\leq \varepsilon\}
$$
with at most one exception. If such an exceptional value exists, it is referred to as the \emph{Picard exceptional value} with respect to $\arg z=\theta$.
We need the following result due to Julia \cite{Julia}.
\begin{lemma}[Julia \cite{Julia}]\label{lemma-Julia}
The Julia direction always exists for any transcendental entire function.
\end{lemma}
As a consequence, we derive the following covering property.
\begin{proposition}\label{cor-covering}
Let $f$ be a transcendental entire function, and suppose that the ray $\arg z=\theta$, $\theta\in [0, 2\pi)$ is a Julia direction of $f$, and let $K$ be a compact set that is disjoint from the possible Picard exception value with respect to the ray $\arg z=\theta$. Then for any $\varepsilon>0$, there exist $R_1, R_2>0$ with $R_2>R_1$ such that
$$
K\subset f(\Omega_{\varepsilon}(\theta; R_1, R_2)),
$$
where 
$$
\Omega_{\varepsilon}(\theta; R_1, R_2)
:=\{z\in \mathbb{C}: |\arg z-\theta|\leq \varepsilon, R_1\leq |z|\leq R_2\}.
$$
\end{proposition}
\begin{proof}
For any $w_0\in K$, by Lemma \ref{lemma-Julia}, there exist infinitely many pre-images $\{z_{0n}\}_{n=1}^{\infty}$ of $w_0$ in $\Omega_{\varepsilon}(\theta)$. Choose $m\in\mathbb{N}$ such that
$|z_{0m}|>R_1$.
Since $f$ is an open mapping, for any  sufficiently small neighbourhood $V_{0}$ of $w_0$, there exists a neighbourhood $U_{z_{0m}}$ of $z_{0m}$ in $\{z: |z|>R_1\}$ such that
$$
V_0\subset f(U_{z_{0m}}).
$$
By compactness of $K$ and the assumption that $K$ avoids the possible Picard exceptional value with respect to the ray $\arg z=\theta$, we can cover $K$ with finitely many neighbourhood $V_0, V_1, \cdots, V_s$, each corresponding to some $w_j\in K$ and a pre-image $z_{jm}\in\Omega_{\varepsilon}(\theta)$ of $w_j$ with $|z_{jm}|>R_1$, such that 
$$
V_j\subset f(U_{z_{jm}})\ \text{for}\ j=0, 1,\cdots, s.
$$
Define $$R_2=\sup\left\{|z|: z\in \bigcup_{j=0}^{s}U_{z_{jm}} \right\}.$$
Then
$$K\subset\bigcup_{j=0}^sV_j\subset f\left(\bigcup_{j=0}^s U_{z_{jm}}\right)\subset f(\Omega_{\varepsilon}(\theta; R_1, R_2)).$$
This completes the proof.

\end{proof}

Throughout this paper, we frequently apply Ahlfors’ three islands theorem for entire functions. For convenience, we state it below; further details can be found in \cite{Ahlfors35, Berg00}, and in the lecture note \cite{Bishop}.
Recall that a map $f:\Omega\to\hat{\C}$ is said to have a simple island over a Jordan domain $D$ if there is a component $W$ of $f^{-1}(D)$ with $\overline{W}\subset\Omega$ such that $f:W\to D$ is conformal.
\begin{lemma}[Ahlfors' three islands theorem \cite{Ahlfors35}]\label{lem-Ahl-5}
Let $D_1, \cdots, D_3$ be three Jordan
domains on the Riemann sphere with pairwise disjoint closures. 
 Let $\mathcal{F}$ be a family of holomorphic functions $f:\Omega\to\C$ so that 
 no element of $\mathcal{F}$ has a simple island over any of the three domains, or equivalently, no subdomain of $\Omega$ is conformally mapped (one-to-one) onto one of the domains $D_j$ by any $f\in\mathcal{F}$, then $\mathcal{F}$ is normal on $\Omega$.
\end{lemma}

It is known from Lemma \ref{lemma-Julia} that there always exists a Julia direction $\arg z=\theta$ for any transcendental entire function $f$.
Consequently, for any bounded sequence $\omega=(\omega_n)_{n=1}^{\infty}$, the union of all Picard exceptional values of the sequence $\{f_{\omega_j}\}_{j=1}^{\infty}$ with respect to $\arg z=\theta$ is bounded and contained in a disk $D(0, \rho)$ for some $\rho>0$.
\begin{lemma}\label{lem-covering}
   For any
$z_0\in\mathcal{J}(\{f_{\omega}^n\}_{n=1}^{\infty})$, and any $r>0, R_2>R_1>C\rho+C$, there exists a sequence $\{n_k\}_{k=1}^{\infty}$ tending to infinity, such that
$$
A(0; R_1, R_2)\subset f_{\omega}^{n_k}(D(z_0, r))
$$
for all $k\in \mathbb{N}$.
\end{lemma}

\begin{proof}
Let $\arg z=\theta$ be a Julia direction of $f$. 
For any $R_1, R_2>C\rho+C$, Proposition \ref{cor-covering} yields three disjoint closed Jordan disks $D_1, D_2, D_3$ such that 
$$
f(D_i)\supset A\left(0; \frac{1}{C}(R_1-C), C(R_2+C)\right)
$$
and hence
$$
f_{\omega_k}(D_i)\supset A(0; R_1, R_2)
$$
for all $k\in \mathbb{N}$ and $i=1, 2, 3$. 

Since
$\{f_{\omega}^{n}\}_{n\in\N}$ is not normal on $D(z_0, r)$, by Ahlfors' three islands theorem (Lemma \ref{lem-Ahl-5}), 
there exist $j\in\{1, 2, 3\}$, a sequence $\{U_k\}_{k=1}^{\infty}$ of Jordan disks  in $D(z_0, r)$ and a sequence $\{m_k\}_{k\in\N}$  of integers such that each $f_{\omega}^{m_k}: U_k\to D_j$ is conformal. Therefore,
$$
f_{\omega}^{1+m_k}(D(z_0,r))\supset f_{\omega_{1+m_k}}(f_{\omega}^{m_k}D(z_0, r))
\supset f_{\omega_{1+m_k}}(D_j)\supset A(0; R_1, R_2).
$$
Setting $n_k=1+m_k$ for each $k$ completes the proof. 
\end{proof}

In \cite{Erem89}, Eremenko, based on the Wiman-Valiron theory, constructed a point in the escaping set $I(f)$. Later, Rippon and Stallard \cite{RiS12} adapted Eremenko's construction and established further results on the behaviour of transcendental entire functions
near many points where the maximum modulus is attained.
Motivated by these works, we now introduce a non-autonomous version of the maximum modulus iteration and prove corresponding extensions of results due to Eremenko \cite{Erem89} and Rippon–Stallard \cite{RiS12}.

Recall the definitions: $$M_{\omega}^0(R)=R\ \text{and}\ M_{\omega}^{k}(R)=M(M_{\omega}^{k-1}(R), f_{\omega_k})=M_{\sigma^{\ell}\omega}^{k-\ell}(M_{\omega}^{\ell}(R))$$ for all $k> \ell\geq 0$.

Then, the following lemma generalizes a result of Eremenko \cite{Erem89} and Rippon–Stallard (see \cite[Theorem 2.5]{RiS12}) to the non-autonomous setting.
\begin{lemma}\label{lemma-non-autonomous-Eremenko-point}
For every
$\varepsilon>0$ and every $C>1$, there exists
$R_0=R_0(f,C,\varepsilon)>0$ with the following property. 

If
$R>R_0$ and $\omega=(\omega_n)_{n=1}^{\infty}$ is a $C$-bounded sequence, then
there exists a point $z_0$ with
\(
        R\leq |z_0|\leq (1+\varepsilon)R
\)
such that
\[
        |f_\omega^n(z_0)|\geq M_\omega^n(R),\qquad n\geq 1.
\]
Consequently,
\[
        M((1+\varepsilon)R,f_\omega^n)\geq M_\omega^n(R),
        \qquad n\geq 1 .
\]
\end{lemma}
Since the proof of Lemma \ref{lemma-non-autonomous-Eremenko-point} follows a strategy similar to that of \cite[Theorem 2.5]{RiS12}, we provide the details in the Appendix (Section \ref{sec:Appendix}).

\begin{lemma}\label{lemin}
Let $f$ be a transcendental entire function and $\omega=(\omega_n)_{n=1}^{\infty}$ be a $C$-bounded sequence.
Then, there exists $R_1>0$, such that for any $\alpha\in (1, \infty)$, any $r\geq R_1$ and any $n\in \mathbb{N}$,
$$
\log M_{\omega}(r^\alpha, f_{\omega}^n)\geq \alpha \log M(r, f_{\omega}^n)
$$
and
$$
\log M_{\omega}^n(r^\alpha)\geq \alpha \log M_{\omega}^n(r).
$$
\end{lemma}
\begin{proof}
The proof is indeed inspired by \cite[Theorem 2.2]{BRS}. 
Define
\[
\phi_n(t):=\log M(e^t,f_\omega^n),\ 
\Phi_n(t):=\log M_\omega^n(e^t),
\ \text{and}\
\psi_j(t):=\log M(e^t,f_{\omega_j}),\quad j\in\mathbb N.
\]
Then,
\(
\Phi_n=\psi_n\circ\psi_{n-1}\circ\cdots\circ\psi_1.
\) Since
\(
f_{\omega_j}(z)=\lambda_j f(z)+\mu_j
\)
and $\omega$ is $C$-bounded, we have
\[
\frac1C M(r,f)-C
\leq M(r,f_{\omega_j})
\leq C M(r,f)+C,
\]
and then,
\[
\inf_{j\in\mathbb N}\frac{\psi_j(t)}t\longrightarrow\infty
\qquad (t\to\infty),
\]
and, for every fixed $a>0$,
\[
\sup_{j\in\mathbb N}\frac{\psi_j(a)}a<\infty.
\]
Choose $b>a$ sufficiently large so that
\[
\inf_{j\in\mathbb N}\frac{\psi_j(b)}b
\geq
\max\left\{
1,\,
\sup_{j\in\mathbb N}\frac{\psi_j(a)}a
\right\}.
\]
Thus, for every $j$,
\begin{equation}\label{eq-uniform-growth}
\frac{\psi_j(b)}b\geq\frac{\psi_j(a)}a
\quad\text{and}\quad
\psi_j(b)\geq b.
\end{equation}
By the convexity of $\psi_j$ and \eqref{eq-uniform-growth}, we have 
\[
\frac{\psi_j(s)-\psi_j(b)}{s-b}
\geq
\frac{\psi_j(b)-\psi_j(a)}{b-a}
\geq
\frac{\psi_j(b)}b,\quad s\ge b.
\]
 which implies 
 \[
\frac{\psi_j(s)}s\geq\frac{\psi_j(b)}b\geq\frac{\psi_j(a)}a,
\] and hence
\[
\frac{\psi_j(t)-\psi_j(s)}{t-s}
\geq
\frac{\psi_j(s)-\psi_j(a)}{s-a}
\geq
\frac{\psi_j(s)}s, \quad t>s\ge b.
\]
Therefore, the function 
\( \psi_j(t)/t
\)
is non-decreasing on $[b,\infty)$, uniformly in $j$.

Next, we first prove
\[
\Phi_n(\alpha t)\geq\alpha\Phi_n(t),
\qquad \alpha\geq1,\quad t\geq b.
\]
This follows by induction on $n$. The case $n=1$ follows from the
monotonicity of $\psi_1(t)/t$. If it holds for $n-1$, then
$\Phi_{n-1}(t)\geq b$ and
\[
\begin{aligned}
\Phi_n(\alpha t)
&=\psi_n\bigl(\Phi_{n-1}(\alpha t)\bigr)\geq \psi_n\bigl(\alpha\Phi_{n-1}(t)\bigr)\geq \alpha\psi_n\bigl(\Phi_{n-1}(t)\bigr)=\alpha\Phi_n(t).
\end{aligned}
\]
Thus,
\[
\log M_\omega^n(r^\alpha)
\geq
\alpha\log M_\omega^n(r),\quad r\geq e^b.
\]

It remains to prove the corresponding estimate for \(f_\omega^n\). Clearly,
\[
M(r,f_\omega^n)\leq M_\omega^n(r),
\quad\text{hence}\quad
\phi_n(t)\leq\Phi_n(t).
\]
On the other hand, Lemma~\ref{lemma-non-autonomous-Eremenko-point}
gives a constant $T_0>0$ such that, with $\delta:=\log 2$,
\[
\phi_n(t+\delta)\geq\Phi_n(t),
\qquad t\geq T_0.
\]
 Increase $b$, if necessary, so that $b\geq T_0$, and set
\[
B:=\sup_{j\in\mathbb N}\frac{\psi_j(b)}b<\infty.
\]
Choose $x\geq\max\{b,\delta\}$ such that
\[
\inf_{j\in\mathbb N}\frac{\psi_j(x)}x\geq2B.
\]
By the monotonicity of \(\psi_j(t)/t\) on \([b,\infty)\), applied along the
two orbits generated from \(x\) and \(b\), we obtain, for every \(n\),
\[
        \frac{\Phi_n(x)}x
        \geq
        2\frac{\Phi_n(b)}b.
\]
Set \(T=x+\delta\). Since \(x\geq\delta\), it follows that
\[
        \frac{\phi_n(T)}T
        \geq
        \frac{\Phi_n(x)}{x+\delta}
        \geq
        \frac{\Phi_n(b)}b
        \geq
        \frac{\phi_n(b)}b .
\]
 Repeat the same argument of the monotonicity of $\psi_j(t)/t$, we can obtain that
$\phi_n(t)/t$ is non-decreasing on $[T,\infty)$. Taking $t=\alpha s$ yields
\[
\phi_n(\alpha s)\geq\alpha\phi_n(s),
\qquad \alpha\geq1,\quad s\geq T.
\]
Equivalently, we have
\[
\log M(r^\alpha,f_\omega^n)
\geq
\alpha\log M(r,f_\omega^n),\quad r\geq e^T.
\]
Hence, the result follows with $R_1=e^T$.
\end{proof}

\begin{lemma}\label{lemma-loglog-growth-lemma-1}
Let $f$ be a transcendental entire function and $\omega=(\omega_n)_{n=1}^{\infty}$ be a $C$-bounded sequence. Then there exists $r_0>0$, independent of $\omega$, such that
\begin{equation}
\lim_{n\rightarrow\infty}\frac{1}{n}\log^{+}\log^{+}  M_{\omega}^{n}(r)=\infty
\end{equation}
for all $r>r_0$.
\end{lemma}
\begin{proof}

Since \(f\) is transcendental, for every \(q>1\),  
\[
\lim_{r\to\infty}\frac{M(r,f)}{r^q}=\infty.
\]
For any  \(C\)-bounded sequence \(\omega=(\lambda_j,\mu_j)\), 
\[
M(r,f_{\omega_j})\ge |\lambda_j|M(r,f)-|\mu_j|
\ge \frac{1}{C} M(r,f)-C, \quad j\ge 1.
\]
Thus, for any fixed \(q>1\), there exists a constant \(R_q=R_q(f,C)>0\), independent of both \(j\) and \(\omega\), such that
\begin{equation}\label{eq-uniform-growth1}
M(r,f_{\omega_j})\ge r^q \qquad (r\ge R_q,\; j\in\mathbb N). 
\end{equation}

First choose \(q=2\) and fix \(r_0>\max\{R_2,1\}\). Define
\[
R_0:=r,\qquad R_n:=M_{\omega}^n(r)=M(R_{n-1},f_{\omega_n}) \quad(n\ge1,\ r>r_0).
\]
By \eqref{eq-uniform-growth1} with \(q=2\),
\[
R_{n+1}=M(R_n,f_{\omega_{n+1}})\ge R_n^2.
\]
By induction, we get
\[
R_n\ge r^{2^n}\ge r_0^{2^n}\to\infty,
\]
hence, \(R_n\to\infty\) as $n$ goes to infinity.

Now fixed \(q>1\)  and take \(R_q\) as in \eqref{eq-uniform-growth1}. Since \(R_n\to\infty\), there exists \(N=N(q,r)\) such that \(R_N\ge R_q\) and \(
R_n\ge R_{n-1}^q \ge \cdots \ge R_N^{\,q^{n-N}},\ n\ge N.
\)
 Hence, for sufficiently large \(n\),
\[
\frac1n\log^+\log^+ R_n
\ge \frac{n-N}{n}\log q+\frac1n\log\log R_N.
\]
It follows that
\[
\liminf_{n\to\infty}\frac1n\log^+\log^+ M_{\omega}^n(r)
\ge \log q.
\]
Since \(q>1\) is arbitrary, we have
\[
\liminf_{n\to\infty}\frac1n\log^+\log^+ M_{\omega}^n(r)=\infty.
\]

\end{proof}

Finally, we recall some notations from Nevanlinna theory.
The Ahlfors-Shimizu characteristic $T_0(r, f)$ and the Nevanlinna characteristic $T(r, f)$ for entire function $f$ are defined by
$$T_0(r, f):=\int_{0}^r\frac{\mathcal{A}(t,f)}{t}dt,\quad T(r,f)=\frac{1}{2\pi}\int_{0}^{2\pi}
\log^{+}|f(re^{i\theta})|d\theta,
$$ 
where $$\mathcal{A}(r, f):=S(f, D(0,r)):=\dfrac{1}{\pi}\displaystyle\iint_{D(0,r)}(f^{\sharp}(z))^2dxdy.$$ 
By definition, we have the following standard estimates 
$$
\dfrac{T_0(\rho, f)-T_0(r, f)}{\log \rho-\log r}\leq \mathcal{A}(\rho, f)\leq \dfrac{T_0(\rho^2, f)-T_0(\rho, f)}{\log \rho}, \rho>r.
$$
We now proceed to the proof of Theorem \ref{thm-combined} for the transcendental case.
\begin{proof}[Proof of Theorem \ref{thm-combined}] 
Let $z\in\mathcal{J}(\{f_{\omega}^n\}_{n=1}^{\infty})$ and $U$ be a neighbourhood of $z$. For each $k\geq 1$,  define $$\tau^{(k)}=\sigma^{n_k}\omega\quad \text{and}\quad g=f_{\tau^{(k)}}^n.$$ 
By Lemma \ref{lem-covering}, for $R>r^2$, we have
\begin{eqnarray*}
    S(f_{\omega}^{n+n_k}, U)&\geq& S(f_{\tau^{(k)}}^n, A(0; r, R))\geq \mathcal{A}(R, g)-\mathcal{A}(r, g)\\
    &\geq& \dfrac{T_0(R, g)-T_0(r, g)}{\log R-\log r}-\dfrac{T_0(r^2, g)-T_0(r, g)}{\log r}.
\end{eqnarray*}
Using the relation 
$$|T(r, g)-T_0(r, g)-\log^+|g(0)||\leq\frac{1}{2}\log 2,$$
we obtain
$$S(f_{\omega}^{n+n_k}, U)\geq \dfrac{T(R, g)-T(r, g)}{\log R-\log r}-\dfrac{T(r^2, g)-T(r, g)}{\log r}-2.$$
Hence,
$$S(f_{\omega}^{n+n_k}, U)\geq \dfrac{T(R, g)}{\log R}-2\dfrac{T(r^2, g)}{\log r}-2.$$

From the estimate
$$T(r, g)\leq \log^+M(r, g)\leq \dfrac{R+r}{R-r}T(R,g),$$ we derive that
\begin{eqnarray*}
      S(f_{\omega}^{n+n_k}, U)&\geq& \dfrac{1}{3}\dfrac{\log^+ M(R/2, g)}{\log R}-3\dfrac{\log^+M(r^2, g)}{\log r}\\
  (\text{by\ Lemma}\ \ref{lemma-non-autonomous-Eremenko-point})\quad  &\geq& \dfrac{1}{3}\dfrac{\log^+ M_{\tau^{(k)}}^n(R/4)}{\log R}-3\dfrac{\log^+M_{\tau^{(k)}}^n(r^2)}{\log r}
\end{eqnarray*}
  Let $R_2=M(R/4, f_{\tau_{1}^{(k)}})$ and $R_1=M(r^2, f_{\tau_{1}^{(k)}})$. Then 
  $$ S(f_{\omega}^{n+n_k}, U)\geq \dfrac{1}{3}\dfrac{\log M_{\sigma\tau^{(k)}}^{n-1}(R_2)}{\log R_2}\frac{\log R_2}{\log R}-3\frac{\log M_{\sigma\tau^{(k)}}^{n-1}(R_1)}{\log R_1}\frac{\log R_1}{\log r}.$$
  Since $f_{\tau_{1}^{(k)}}$ is transcendental, it follows that 
  $$\lim_{r\to\infty}\frac{\log M(r, f_{\tau_{1}^{(k)}})}{\log r}=\infty.$$
  Choose $R$ and $r$ such that 
  $$\frac{\log R_1}{\log r}\geq 1\quad\text{and}\quad \frac{\log R_2}{\log R}\geq 24\frac{\log R_1}{\log r}.$$
  Then 
  $$
  S(f_{\omega}^{n+n_k}, U)\geq 4\dfrac{\log M_{\sigma\tau^{(k)}}^{n-1}(R_2)}{\log R_2}-3\frac{\log M_{\sigma\tau^{(k)}}^{n-1}(R_1)}{\log R_1}.
  $$
   By Lemma \ref{lemin}, there exists a large number $R_0>0$ such that for $r\geq R_0$, the function 
   $$
   \dfrac{\log M_{\sigma\tau^{(k)}}^{n-1}(r)}{\log r}
   $$ is non-decreasing in $r$. Therefore, for suitable $R_1, R_2$, we have
   $$S(f_{\omega}^{n+n_k}, U)\geq \dfrac{\log M_{\sigma\tau^{(k)}}^{n-1}(R_1)}{\log R_1}.$$
Applying Lemma \ref{lemma-loglog-growth-lemma-1}, we conclude that $$\lim_{n\to\infty}\frac{1}{n}\log S(f_{\sigma^m\omega}^n,U)=\infty,$$ which completes the proof of Theorem \ref{thm-combined} for transcendental entire functions.
\end{proof}

Here, we give the proof of Theorem \ref{thm-interior}, which is the first application of this characterization of the Julia set.
\begin{proof}[Proof of Theorem \ref{thm-interior}]
We begin by assuming that there exist a point $z_0\in \mathcal{J}(\{f_{\omega}^n\}_{n=1}^{\infty})$ and $r>0$
such that $D(z_0, r)\subset \mathcal{J}(\{f_{\omega}^n\}_{n=1}^{\infty})$. Since $\mathcal{F}(\{f_{\omega}^n\}_{n=1}^{\infty})$ has no escaping Fatou component, we may choose a non-escaping Fatou component $U$, and then there exists a subsequence $\{n_k\}_{k=1}^{\infty}$ such that
$f_{\omega}^{n_k}$ converges locally uniformly to some analytic function $g$ on $U$. 

Suppose that $g$ is non-constant. Let $V$ be an open set in $g(U)$ with $\overline{V}\subset g(U)$. 
Then, for sufficiently large $k$, the iterates
$f_{\omega}^{n_k} (U)$ covers $V$. 
By Lemma \ref{lemma-mapping-property}, we have
$f_{\omega}^{n_k}(D(z_0, r))$ omits $V$ eventually. Applying Montel's theorem, we deduce that
$D(z_0, r)\subset \mathcal{F}(\{f_{\omega}^n\}_{n=1}^{\infty})$, contradicting our assumption. 

Now, suppose that $g\equiv c$ for some constant $c$. Passing to a further subsequence, there exists a sequence $\{k_j\}_j$ in $\{n_k\}_k$ such that \(\omega_{k_j}\to\omega_0\),
for some $\omega_0\in\mathbb{C}^*\times\mathbb{C}$,  and
\begin{equation}\label{eq-mapping-section}
\mathcal{F}(\{f_{\sigma^{{k_j}}\omega}^n\}_{n=1}^{\infty})
\cap D(c, \varepsilon)\neq\emptyset
\end{equation}
for any $\varepsilon>0$.

Note that $f$ has no asymptotic value, by Iversen’s theorem, it has no Picard exceptional value. This property also holds for $af+b$ for any constants $a\neq 0$ and $b$. Thus, for any $\varepsilon>0$, there exist two points $z_1, z_2$ and $r_1>0$ with $|z_1-z_2|\geq 3r_1$ such that $$f_{\omega_0}(D(z_i, r_1))\supset \overline{D(c, 2\varepsilon)}\ \text{for}\ i=1, 2.$$ 
It follows that
\begin{equation}\label{eq-mapping-disk}
f_{\omega_{{k_j}}}(D(z_i, r_1))\supset \overline{D(c, \varepsilon)},\quad i=1,2.
\end{equation} for all sufficiently large $j$.
 From \eqref{eq-mapping-section} and \eqref{eq-mapping-disk}, we have that for $i=1, 2$,
$$
\mathcal{F}(\{f_{\sigma^{{k_j}-1}\omega}^n\}_{n=1}^{\infty})
\cap D(z_i, r_1)\neq\emptyset.
$$
By Lemma \ref{lemma-mapping-property},
this implies that for large $j$,
$f_{\omega}^{{k_j}-1}(D(z_0, r))$ omits two points $a_{j,1}\in D(z_1, r_1)$ and $a_{j, 2}\in D(z_2, r_1)$ with $|a_{j,1}-a_{j,2}|\geq r_1$. Hence, by the generalized Montel theorem \cite[Theorem 3.3.5]{beardon2000iteration}, the family
$\{f_{\omega}^{{k_j}-1}\}_{j\in\mathbb{N}}$
is normal on $D(z_0, r)$. 
Using Corollary \ref{cor-subsequence}, we obtain
$$D(z_0, r)\subset \mathcal{F}(\{f_{\omega}^n\}_{n=1}^{\infty}),
$$
which again leads to a contradiction.  
\end{proof}




\section{Bounded orbits and Julia set}\label{sec3}
In this section, we describe a  characterization of the Julia set for some non-autonomous iteration via the points with bounded orbits. We first  show the existence of  bounded-orbit points (Theorem \ref{thm-bounded-orbit}(a)) through Ahlfors' three islands theorem. Using a similar constructive approach, we prove that the set of points with bounded orbits is dense  in Julia set (Theorem \ref{thm-bounded-orbit}(b)).
\begin{lemma}\label{lem:lambdainequality}
Let \((\lambda_n)_{n=1}^{\infty}\) be a sequence satisfying
\[
        \frac1C<|\lambda_n|<C,
        \qquad
        \Re\lambda_n\geq \frac12+\delta
\]
for some \(C>1\) and \(\delta>0\). Then there exists \(\delta_0>0\) such that,
for every \(0<\varepsilon\leq\delta_0\),
\[
        |1-\lambda_n|\leq (1-\varepsilon)|\lambda_n|+\varepsilon,
        \qquad n\in\mathbb N .
\]
\end{lemma}

\begin{proof}
Since
\(
        |\lambda_n|^2-|1-\lambda_n|^2=2\Re\lambda_n-1\geq 2\delta
\)
and
\(
        |\lambda_n|+|1-\lambda_n|\leq 2C+1,
\)
we have
\[
        |\lambda_n|-|1-\lambda_n|
        \geq \frac{2\delta}{2C+1}=:c>0 .
\]
Choose
\[
        \delta_0=\min\left\{1,\frac{c}{C}\right\}.
\]
If \(0<\varepsilon\leq\delta_0\), then
\[
        \varepsilon|\lambda_n|\leq \varepsilon C\leq c
        \leq |\lambda_n|-|1-\lambda_n|.
\]
Thus
\(
        |1-\lambda_n|
        \leq (1-\varepsilon)|\lambda_n|
        \leq (1-\varepsilon)|\lambda_n|+\varepsilon,
\)
as required.
\end{proof}

First, we consider the following  theorem.
\begin{prop}\label{prop-ahlfors-covering-surface}
For any sufficiently small $\varepsilon>0$ and $C>1$, one of the following alternatives holds;
\begin{enumerate}
\item There exist two constants $r_0$ and $R_0$ with $R_0-r_0>0$ such that at least one connected component of
$f^{-1}(\overline{D(0, C(R_0+C))})$ is contained in $D(0, r_0)$; 
\item There exist two points $z_1, z_2$ and two Jordan domains $W_i, i=1,2$ such that
\begin{itemize}
    \item $\overline{D(z_1, R_1)}\cap\overline{D(z_2, R_2)}=\emptyset$, where $R_i=(1-\varepsilon)|z_i|$ for some $R_1, R_2>0$;
    \item $W_i\subsetneq D(z_i, r_i)\subset D(z_i, R_i),$ and $|z_i|\geq\max\{2C/\varepsilon, 4r_i/\varepsilon\}$ for some $0<r_i<R_i$, $i=1,2$;
    \item the function $f$ maps $W_j$ conformally onto $D(z_i, R_i)$ for $j\neq i$.
\end{itemize} 
\end{enumerate}
\end{prop}
\begin{proof}
Let $g_n(z)=f(2^n z)/2^n$ and $U_k=\{z: 2^k< |z|< 2^{k+1}\}$ for $n, k\in \mathbb{N}$. 

Suppose that some subsequence of $\{g_n\}$ is normal on $U_{k_0}$ for some $k_0$; for simplicity, we still denote this subsequence by $\{g_n\}$ if there is no confusion. 
We claim that the sequence $\{g_n\}$ uniformly converges to infinity on any compact subset of $U_{k_0}$. 

Otherwise, there exists a subsequence $\{n_k\}$ such that $\{g_{n_k}\}$ is locally uniformly convergent to an analytic function $g$ on $U_{k_0}$. Then 
$$\sup_{n_k}\sup_{|z|=2^{k_0}}|g_{n_k}(z)|\leq K,\quad\text{for\ some\ constant}\ K>0.$$ This shows that
$$
\liminf_{r\rightarrow\infty}\frac{M(r, f)}{r}\leq K, 
$$
By the standard Cauchy estimate, this forces $f$ to be a polynomial, which is a contradiction, as $f$ is transcendental. This proves our claim.

Therefore, there exists a sequence of $\{r_n\}_{n=1}^{\infty}$ such that for $n$ sufficiently large,
$$
\min_{|z|=2^{k+1/2}r_n} |f(z)|\geq C(10 \cdot 2^{k+1/2}r_n+C).
$$
It follows that
at least one of the connected components of 
$
f^{-1}(\overline{D(0, C(10 \cdot 2^{k+1/2}r_n+C))})
$ is completely contained in $\overline{D(0, 2^{k+1/2}r_n)}$.
This readily implies Proposition \ref{prop-ahlfors-covering-surface}(i). 

To prove the second part of Proposition \ref{prop-ahlfors-covering-surface},  we introduce some basic terminology from graph theory, which is convenient in our application of Ahlfors' three islands theorem.  

Let $V$ be a finite set of vertices and $E\subset V\times V\backslash \text{diag} (V\times V)$, where 
$\text{diag}(V\times V)=\{(x, x): x\in V\}$. A graph is a pair $(V, E)$.
For any $v\in V$, the outdegree of $v$ is defined as 
$$d^{+}(v)=\sharp \{u\in V: (v, u)\in E\}.$$
A closed path of length $n$ is a tuple $(v_0, v_1, \dots, v_n)\in V^{n+1}$ such that 
$(v_i, v_{i+1})\in E$ for $0\leq i\leq n-1$ and $v_0=v_n$.

\begin{lemma}\label{lemma-2-closed-path}
Let $(V, E)$ be a graph such that $d^{+}(v)\geq \sharp V-3$ for any $v\in V$. If $\sharp V\geq 6$, then there exists at least one closed path of length $2$, that is, $\exists\ (a, b, a)\in V^3$, such that $(a, b)$ and $(b, a)$ are in $E$. 
\end{lemma}
\begin{myproof}
Let $q=\sharp V$. Suppose, for contradiction, that for any pair of distinct vertices $a, b\in V$, at most one of $(a, b)$ or $(b, a)$ belongs to $E$. Then
\begin{equation}\label{eq-upper-bound}
\sharp E\leq \binom{\sharp V }{2}=\frac{q(q-1)}{2}.
\end{equation}
On the other hand, we have
\begin{equation}\label{eq-lower-bound}
\sharp E=\sum_{v\in V}d^{+}(v)\geq q(q-3).
\end{equation}
Combining inequalities \eqref{eq-upper-bound} and \eqref{eq-lower-bound}, we obtain $q\leq 5$, which contradicts the assumption that $q\geq 6$. This completes the proof of Lemma \ref{lemma-2-closed-path}. 
\end{myproof}
\ \ 

We now assume that for every $k\in\N$, no subsequence of $\{g_n\}_{n=1}^{\infty}$ (including the sequence itself) is normal on $U_k$. 
Choose $q\geq 6$ points $\{z_i\}_{i=1}^{q}\subset \bigcup_{k=1}^{\infty}U_{k}$ such that 
\begin{itemize}
\item $g_n$ is not normal at each $z_i$;
\item $\min_{1\leq i<j\leq q}|z_{i}-z_{j}|> (1-\varepsilon)(|z_i|+|z_j|)$.
\end{itemize}

Fix
\[
0<\gamma<
\min_{1\le i\le q}
\left\{
1,\,
\frac{\varepsilon |z_i|}{4},\,
(1-2\varepsilon)|z_i|,\,
\frac{R_i}{C}-C
\right\}.
\]
Consider the disks \(\{D(z_i,\gamma)\}_{i=1}^q\) and
\(\{D(z_j,R_j)\}_{j=1}^q\).
By Ahlfors' three islands theorem and the pigeonhole principle, after
passing to a subsequence \(\{g_{n_k}\}_{k=1}^{\infty}\), we may assume that,
for every \(k\ge 1\) and every \(i=1,\ldots,q\),
\begin{equation}\label{eq-outdegree}
\sharp \{1\leq j\neq i\leq q: g_{n_k} \ \text{has a simple island in} \ D(z_i, \gamma) \ \text{ over } \  D(z_{j}, R_j) \}\geq q-3.
\end{equation}

Now, for fixed $k$, define a graph $(V, E)$ with the vertex set $V=\{1, \dots, q\}$ and
$(i,j)\in E$ if $g_{n}$  has an island in  $D(z_i, \gamma)$  over   $D(z_{j}, R_j) $. By \eqref{eq-outdegree}, we have $$d^{+}(i)\geq q-3.$$ 
Since $q\geq 6$, Lemma \ref{lemma-2-closed-path} implies that there exists two distinct indices $i_1, j_1\in V$ such that both $(i_1, j_1)\in E$ and $(j_1, i_1)\in E$. Hence, there are simple islands
\[
        U_{j_1, k}\subset  D(z_{j_1}, \gamma),\qquad
        U_{i_1, k}\subset D(z_{i_1}, \gamma),
\]
such that 
\[
        g_{n_k}:U_{j_1,k}\to D(z_{i_1}, R_{i_1}),\qquad
        g_{n_k}:U_{i_1,k}\to D(z_{j_1}, R_{j_1})
\]
are conformal maps. 

Recalling that \(g_n(z)=f(2^n z)/2^n\), we now rescale these two islands back
to the original function \(f\). Choose \(k\) sufficiently large so that
\[
        2^{n_k}|z_{i_1}|\geq \frac{2C}{\varepsilon},
        \qquad
        2^{n_k}|z_{j_1}|\geq \frac{2C}{\varepsilon}.
\]
Set
\[
        \widetilde z_1=2^{n_k}z_{i_1},\qquad
        \widetilde z_2=2^{n_k}z_{j_1},
\]
\[
        \widetilde R_1=2^{n_k}R_{i_1},\qquad
        \widetilde R_2=2^{n_k}R_{j_1},
        \qquad
        \widetilde r_1=\widetilde r_2=2^{n_k}\gamma,
\]
and
\[
        W_1=2^{n_k}U_{i_1,k},\qquad
        W_2=2^{n_k}U_{j_1,k}.
\]
Then
\[
        \overline{W_\nu}\subset D(\widetilde z_\nu,\widetilde r_\nu)
        \subset D(\widetilde z_\nu,\widetilde R_\nu),
        \qquad \nu=1,2.
\]
Moreover, since \(R_i=(1-\varepsilon)|z_i|\), we have
\[
        \widetilde R_\nu=(1-\varepsilon)|\widetilde z_\nu|,
        \qquad \nu=1,2.
\]
The separation condition on \(z_{i_1}\) and \(z_{j_1}\) gives
\[
        |\widetilde z_1-\widetilde z_2|
        =2^{n_k}|z_{i_1}-z_{j_1}|
        >2^{n_k}(R_{i_1}+R_{j_1})
        =\widetilde R_1+\widetilde R_2,
\]
and hence
\[
        D(\widetilde z_1,\widetilde R_1)
        \cap D(\widetilde z_2,\widetilde R_2)=\emptyset .
\]
By the choice of \(\gamma\), we also have
\[
        |\widetilde z_\nu|
        =2^{n_k}|z_{i_\nu}|
        \geq \frac{4\cdot 2^{n_k}\gamma}{\varepsilon}
        =\frac{4\widetilde r_\nu}{\varepsilon},
        \qquad \nu=1,2,
\]
where \(i_1\) and \(i_2\) denote the two indices \(i_1\) and \(j_1\),
respectively. Together with the choice of \(k\), this gives
\[
        |\widetilde z_\nu|
        \geq
        \max\left\{
        \frac{2C}{\varepsilon},
        \frac{4\widetilde r_\nu}{\varepsilon}
        \right\},
        \qquad \nu=1,2.
\]
Finally, since
\[
        g_{n_k}:U_{i_1,k}\to D(z_{j_1},R_{j_1}),
        \qquad
        g_{n_k}:U_{j_1,k}\to D(z_{i_1},R_{i_1})
\]
are conformal, and \(g_{n_k}(z)=f(2^{n_k}z)/2^{n_k}\), it follows that
\[
        f:W_1\to D(\widetilde z_2,\widetilde R_2),
        \qquad
        f:W_2\to D(\widetilde z_1,\widetilde R_1)
\]
are conformal. Therefore, we obtain Proposition
\ref{prop-ahlfors-covering-surface}(ii).
\end{proof}

Applying Proposition \ref{prop-ahlfors-covering-surface}, we now prove that
$\mathcal{K}(\{f_{\omega}^n\}_{n=1}^{\infty})\neq \emptyset$ and the density of $\mathcal{K}(\{f_{\omega}^n\}_{n=1}^{\infty})$ in the Julia set.
\begin{proof}[Proof of Theorem \ref{thm-bounded-orbit}(a)]
According to Proposition \ref{prop-ahlfors-covering-surface}, we consider the following two cases.

\noindent\textbf{Case (i):}\quad Suppose that the transcendental entire function $f$ satisfies Proposition \ref{prop-ahlfors-covering-surface}(i). Then
for any $C$-bounded sequence $\omega$, we have
$$f_{\omega_n}^{-1}(\overline{D(0, R_0)})\subset 
f^{-1}(\overline{D(0, C(R_0+C))}),\ n\in\N.$$
 It follows that there exists a connected component $U_n$ of $f_{\omega_n}^{-1}(D(0, R_0))$
such that $U_n\subset D(0, r_0)\subset \overline{D(0, R_0)}$. So, for each $n\in \mathbb{N}$,
we define
$$
K_n=\{z\in \overline{D(0, R_0)}: f_{\omega}^{k}(z)\in \overline{D(0, R_0)}, 1\leq k\leq n \}.
$$ 
Obviously, $\{K_n\}_n$ is a nested sequence of compact sets and
$\displaystyle\bigcap_{n=1}^{\infty}K_n\neq\emptyset $. Therefore, taking $z'\in\displaystyle\bigcap_{n=1}^{\infty}K_n$, we have $f_{\omega}^n(z')\in D(0, C(R_0+C))$ for all $n\in\N$, which implies $\mathcal{K}(\{f_{\omega}^n\}_{n=1}^{\infty})\neq\emptyset$.

\noindent\textbf{Case (ii):} 
Suppose that the transcendental entire function $f$ satisfies Proposition \ref{prop-ahlfors-covering-surface}(ii). In this case, we claim that for each $n\in \mathbb{N}$, 
$$f_{\omega_n}(D(z_1, r_1))\supset D(z_2, 2r_2)$$
and
$$f_{\omega_n}(D(z_2, r_2))\supset D(z_1, 2r_1).$$
Without loss of generality, we only prove 
$f_{\omega_n}(D(z_1, r_1))\supset D(z_2, 2r_2).$
Noting that
\begin{align*}
f_{\omega_n}(D(z_1, r_1))&=\lambda_n f(D(z_1, r_1))+\mu_n\\
&\supset\lambda_n \overline{D(z_2, R_2)}+\mu_n=\overline{D(\lambda_n z_2+\mu_n, |\lambda_n|R_2)}
\end{align*}
and as $\Re\lambda_n\geq \frac12+\delta$, it follows from Lemma \ref{lem:lambdainequality} that
\begin{align*}
&|z_2-\lambda_n z_2-\mu_n|-(|\lambda_n|R_2-2r_2)
\leq
|(1-\lambda_n)z_2|+C-|\lambda_n|R_2+2r_2\\
\leq &|z_2|\left(|1-\lambda_n|+\frac{C}{|z_2|}
-(1-\varepsilon)|\lambda_n|+\frac{2r_2}{|z_2|}\right)
\leq |z_2|\left(|1-\lambda_n|
-(1-\varepsilon)|\lambda_n|+\varepsilon\right)\leq 0,
\end{align*}
and then
$$
f_{\omega_n}^{-1}\circ f_{\omega_{n+1}}^{-1}(\overline{D(z_1, r_1)})\subset \overline{D(z_1, r_1)}. 
$$
Similarly, one can show that
$\{(f_{\omega}^{2n})^{-1}(\overline{D(z_1, R_1)})\}_{n=1}^{\infty}$ contains a nested sequence $\{W_n\}_{n=1}^{\infty}$ of compact connected components. Thus
$$\emptyset \neq \bigcap_{n=1}^{\infty} W_n
\subset \mathcal{K}(\{f_{\omega}^n\}_{n=1}^{\infty}).$$

\end{proof}

We now prove the density of the set of points with bounded orbits, following a structure similar to the proof of Theorem \ref{thm-bounded-orbit}(a)
\begin{proof}[Proof of Theorem \ref{thm-bounded-orbit}(b)]
 We divide the proof into two cases, according to Proposition \ref{prop-ahlfors-covering-surface}. 

\noindent\textbf{Case 1}: 
Suppose that $f$ satisfies Proposition \ref{prop-ahlfors-covering-surface}(i). Then there exist $R> r>0$ such that some connected component of $f^{-1}(\overline{D(0, C(R+C))})$ is contained in $D(0, r)$. 
Hence, for each $\omega_j$, there exists a connected component of $f_{\omega_j}^{-1}(\overline{D(0, R)})$ contained in $D(0, R)$. This implies $$\mathcal{K}(\{f_{\sigma^j\omega}^n\}_{n=1}
^{\infty})\cap \overline{D(0, R)}\neq\emptyset,\quad
\text{for any}\ j\in \mathbb{N}.$$
Now, take $R_1=C(R+C)$. We claim that $f^{-1}(D(0, R_1))$ has infinitely many simply connected closed domains. Indeed, this follows from the fact that each connected component of $f^{-1}(D(0, R_1))$ is bounded and $f$ is proper on each component.

 Assume that $z_0\in \mathcal{J} (\{f_{\omega}^n\}_{n=1}^{\infty})$, then $\{f_{\omega}^n\}_{n=1}^{\infty}$ is not normal on $D(z_0, r')$ for any $r'>0$. Let $U_i, i=1, 2,3$ be three connected components of $f^{-1}(D(0, R_1))$. By Ahlfors' three islands theorem, there exist $k\in\N$ and a domain $V_k\subset D(z_0, r')$ such that $f_{\omega}^{k}:V_k\to U_j$ is conformal for some $j\in\{1,2,3\}$.
Then 
\begin{align*}
f_{\omega}^{k+1}(V_k)&=f_{\omega_{k+1}}(U_j)=
\lambda_{k+1}f(U_j)+\mu_{k+1}\\
&=\lambda_{k+1}D(0, C(R+C))+\mu_n=D(\mu_n, |\lambda_{k+1}C(R+C)|)\\
&\supset D(\mu_n, R+C)\supset D(0, R).
\end{align*}
Since $\mathcal{K}(\{f_{\sigma^{k+1}\omega}^n\}_{n=1}
^{\infty})\cap \overline{D(0, R)}\neq\emptyset$, it follows that 
$$D(z_0, r')\cap (f_{\omega}^{k+1})^{-1}(\mathcal{K}(\{f_{\sigma^{k+1}\omega}^n\}_{n=1}
^{\infty})\cap \overline{D(0, R)})\neq\emptyset.$$ 
Therefore, for any $r'>0$, 
$$D(z_0, r')\cap \mathcal{K}(\{f_{\omega}^n\}_{n=1}^{\infty})\neq\emptyset.$$
Actually, we can choose a point $$z\in D(z_0, r')\cap \mathcal{K}(\{f_{\omega}^n\}_{n=1}^{\infty})$$ with a strongly expanding property. Hence, by the Schwarz lemma, we have
\[
\bigl|(f_\omega^n)'(z)\bigr|\longrightarrow\infty\ \text{as}\ n\to\infty.
\]
Since the forward orbit
$\{f_\omega^n(z)\}_{n\geq1}$ is bounded, it follows that
\[
(f_\omega^n)^\#(z)
=
\frac{\bigl|(f_\omega^n)'(z)\bigr|}
{1+\bigl|f_\omega^n(z)\bigr|^2}
\longrightarrow\infty.
\]
By Marty's criterion, the family $\{f_\omega^n\}_{n=1}^{\infty}$ is not
normal in any neighbourhood of $z$. Therefore,
\[
z\in \mathcal{J}\bigl(\{f_\omega^n\}_{n=1}^{\infty}\bigr)\cap D(z_0, r')\cap \mathcal{K}(\{f_{\omega}^n\}_{n=1}^{\infty}).
\]

\noindent\textbf{Case 2:} Suppose that $f$ satisfies Proposition \ref{prop-ahlfors-covering-surface}(ii). From the proof of Proposition \ref{prop-ahlfors-covering-surface}(ii), for any constant $L>0$, one may construct three families $\{\mathcal{G}_i\}_{i=1}^{3}$
of Jordan disks such that
\begin{enumerate}
\item[1)] each $\mathcal{G}_i=\{U_{i, 1}, U_{i, 2}, V_{i, 1}, V_{i, 2}\}$ consists of four Jordan disks;
\item[2)] for $i\neq j$, 
$$
dist(\mathcal{G}_i, \mathcal{G}_j)\geq L;
$$    
\item[3)] for $i\in {1, 2, 3}$ and $j\in\{1,2\}$, 
$$V_{i,j}\subset U_{i,j}\subsetneq D(z_{i,j}, r_{i,j})\subset D(z_{i,j}, R_{i,j})$$ for some points $z_{i,j}$, $0<r_{i,j}<R_{i,j}$ and $f$ is conformal from $V_{i,1}$ onto $U_{i,2}$ and also from $V_{i,2}$ onto $U_{i,1}$. 
\end{enumerate}
Similarly, for any $k\in\N$, we can show that 
$$f_{\omega_k}^{-1}\circ f_{\omega_{k+1}}^{-1}(\overline{D(z_{i,j}, R_{i,j})})\subset D(z_{i,j}, R_{i,j}),\ i=1,2,3;\ j=1,2. $$
This implies that for $i=1, 2, 3$,
$$
K(\{f_{\sigma^{k}\omega}^{2n}\}_{n=1}^{\infty})\cap
D(z_{i, 1}, r_{i, 1})\neq \emptyset,\quad\text{for all}\ k\in\mathbb{N}.
$$
Now, take $z_0\in\mathcal{J}(\{f_{\omega}^n\}_{n=1}^{\infty})$. Applying Ahlfors' three islands theorem again, there exist $2m\in \mathbb{N}$, $l\in \{1, 2, 3\}$ and a Jordan disk $V_{m}$ in $D(z_0, r)$ such that $$f_{\omega}^{2m}(V_m)=D(z_{l, 1}, r_{l, 1}).$$ 
By repeating the pull-back argument as in Case 1, we thereby obtain the desired result.
\end{proof}

\section{The escaping set and the Julia set}\label{sec4}

In this section, we study fundamental properties of the escaping set
and its relationship with the Julia set for non-autonomous affine
perturbations. 
In the autonomous setting, the concept of the fast escaping set $A(f)$ originated with Bergweiler and Hinkkanen \cite{BH99}. Subsequently, Rippon and Stallard \cite{RiS12} studied each level of $A(f)$, and gave a number of interesting results on the structure of this set $A(f)$. In particular, they established that boundaries of fast escaping Fatou components maintain maximal escape rates to infinity, leading to significant new results and considerable improvements to existing results on $A(f)$.
We adapt this point of view to the present non-autonomous setting. We
first introduce the non-autonomous fast escaping set and establish its
non-emptiness. Combining this result with the covering properties
obtained in Section~\ref{sec2}, we then prove Theorem \ref{thm:escaping}.

We next investigate how fast escape propagates within a Fatou
component. In general, such propagation may involve the loss of
finitely many levels. Under an additional comparison condition (see \eqref{eq:SG}) between
maximum-modulus iterations starting at two consecutive shifts, we
recover the classical one-level propagation property Rippon and Stallard \cite{RiS12} and obtain fast
escaping points in the Julia set.

Fix $R>1$ sufficiently large that
\(
M(r,f)>C(r+C),\ r\geq R,
\)
where $C$ is the constant occurring in the definition of a
$C$-bounded sequence. Since
\[
M(r,f_{\omega_k})
\geq
\frac{1}{C}M(r,f)-C>r,
\qquad r\geq R,
\]
the iterated maximum moduli tend to infinity uniformly with respect
to the initial shift. More precisely,
\begin{equation}\label{eq-equivalent}
\lim_{n\to\infty}
\inf_{j\in\mathbb N_0}
M_{\sigma^j\omega}^{\,n}(R)
=
\infty,
\end{equation}
where $\mathbb N_0=\mathbb N\cup\{0\}$.

The fast escaping set associated with the sequence
$\{f_\omega^n\}_{n=1}^{\infty}$ is defined by
\[
A(\{f_\omega^n\}_{n=1}^{\infty})
:=
\left\{
z\in\mathbb C:
\begin{array}{l}
\text{there exists }j\in\mathbb N_0\text{ such that}\\[1mm]
|f_\omega^n(z)|
\geq
M_{\sigma^j\omega}^{\,n-j}(R)
\text{ for every }n\geq j
\end{array}
\right\}.
\]
In view of \eqref{eq-equivalent} and the monotonicity of the maximum
modulus, this definition is independent of the particular sufficiently
large choice of $R$.

For each $j\in\mathbb N_0$, the $j$-th level of the fast escaping set
is defined by
\[
A_R^j(\{f_\omega^n\}_{n=1}^{\infty})
:=
\left\{
z\in\mathbb C:
|f_\omega^n(z)|
\geq
M_{\sigma^j\omega}^{\,n-j}(R)
\text{ for every }n\geq j
\right\}.
\]
Each level $A_R^j(\{f_\omega^n\})$ is closed, and
\[
A(\{f_\omega^n\}_{n=1}^{\infty})
=
\bigcup_{j\in\mathbb N_0}
A_R^j(\{f_\omega^n\}_{n=1}^{\infty}).
\]
Moreover,
\[
A_R^j(\{f_\omega^n\}_{n=1}^{\infty})
\subset
A_R^{j+1}(\{f_\omega^n\}_{n=1}^{\infty})
\subset
A(\{f_\omega^n\}_{n=1}^{\infty}).
\]
Indeed,
\[
M_{\sigma^j\omega}^{\,n-j}(R)
=
M_{\sigma^{j+1}\omega}^{\,n-j-1}
\bigl(M(R,f_{\omega_{j+1}})\bigr),
\]
and our choice of $R$ ensures that
\[
M(R,f_{\omega_{j+1}})>R.
\]

The non-autonomous version of the
Eremenko--Rippon--Stallard construction given in
Lemma~\ref{lemma-non-autonomous-Eremenko-point} immediately yields points whose orbits
satisfy the defining inequalities (0-th level) of the fast escaping set.  We record
this direct consequence as follows.

\begin{theorem}\label{thm-fast-escaping-nonempty}
\(
A(\{f_\omega^n\}_{n=1}^{\infty})\neq\varnothing,
\)
and consequently,
\(
I(\{f_\omega^n\}_{n=1}^{\infty})\neq\varnothing.
\)
\end{theorem}

We now combine the preceding non-emptiness result with the covering
properties established in Section~\ref{sec2}. This gives the
non-autonomous analogue of the boundary characterization of escaping sets.

\begin{proof}[Proof of Theorem~\ref{thm:escaping}]
By Theorem~\ref{thm-fast-escaping-nonempty}, the escaping set is
non-empty. It remains to prove that
\[
\mathcal J(\{f_\omega^n\}_{n=1}^{\infty})
=
\partial I(\{f_\omega^n\}_{n=1}^{\infty}).
\]

It is easy to see that $\partial I(\{f_{\omega}^n\}_{n=1}^{\infty})\subset\mathcal{J}(\{f_{\omega}^n\}_{n=1}^{\infty})$ by normality.
Thus, it remains to show that 
$$\mathcal{J}(\{f_{\omega}^n\}_{n=1}^{\infty})\subset\partial I(\{f_{\omega}^n\}_{n=1}^{\infty}).$$
Indeed, it is equivalent to prove that $$\mathcal{J}(\{f_{\omega}^n\}_{n=1}^{\infty})\subset \overline{I(\{f_{\omega}^n\}_{n=1}^{\infty})}\quad \text{and}\quad \text{Int}(I(\{f_{\omega}^n\}_{n=1}^{\infty}))\cap\mathcal{J}(\{f_{\omega}^n\}_{n=1}^{\infty})=\emptyset.$$
 To establish the first inclusion, let
\[
z\in\mathcal J(\{f_\omega^n\}_{n=1}^{\infty})
\]
and let $V=D(z,r)$ be an arbitrary neighbourhood of $z$.
By Lemma~\ref{lemma-non-autonomous-Eremenko-point}, there exists
$\rho_0>0$ such that, for every $\rho\geq\rho_0$ and every
$m\in\mathbb N_0$,
\[
I(\{f_{\sigma^m\omega}^n\}_{n=1}^{\infty})
\cap
A(0;\rho,2\rho)
\neq\varnothing.
\]
Choose $\rho\geq\rho_0$. By Lemma~\ref{lem-covering}, there exists an
integer $n_k$ such that
\[
f_\omega^{n_k}(V)
\supset
A(0;\rho,2\rho).
\]
It follows that
\[
f_\omega^{n_k}(V)
\cap
I(\{f_{\sigma^{n_k}\omega}^n\}_{n=1}^{\infty})
\neq\varnothing.
\]
Choose
\[
w\in
f_\omega^{n_k}(V)
\cap
I(\{f_{\sigma^{n_k}\omega}^n\}_{n=1}^{\infty})
\]
and $v\in V$ such that $f_\omega^{n_k}(v)=w$. Then
\[
f_\omega^{n_k+m}(v)
=
f_{\sigma^{n_k}\omega}^m(w)
\longrightarrow\infty
\qquad(m\to\infty),
\]
and hence
\[
v\in I(\{f_\omega^n\}_{n=1}^{\infty}).
\]
Thus every neighbourhood of $z$ intersects the escaping set, so
\[
z\in
\overline{I(\{f_\omega^n\}_{n=1}^{\infty})}.
\]

Finally, we prove
\[
\operatorname{Int}
I(\{f_\omega^n\}_{n=1}^{\infty})
\subset
\mathcal F(\{f_\omega^n\}_{n=1}^{\infty}).
\]
Indeed, on every relatively compact connected subset of
$\operatorname{Int} I(\{f_\omega^n\})$, the standard Harnack inequality
shows that the iterates tend locally uniformly to infinity. Therefore,
\[
\operatorname{Int}
I(\{f_\omega^n\}_{n=1}^{\infty})
\cap
\mathcal J(\{f_\omega^n\}_{n=1}^{\infty})
=
\varnothing.
\]
Combining the first inclusions gives
\[
\mathcal J(\{f_\omega^n\}_{n=1}^{\infty})
=
\partial I(\{f_\omega^n\}_{n=1}^{\infty}).
\]
\end{proof}

The preceding result describes the global relationship between the
escaping set and the Julia set. We now address a finer question:
whether the fast escape of one point propagates to the remaining
points of the same Fatou component.
In the autonomous setting, Rippon and Stallard \cite{RiS12} proved that if a Fatou
component intersects one level of the fast escaping set, then its
closure lies in the next level. In the present non-autonomous setting,
the maximum-modulus sequence appearing in the definition depends on
the initial shift. Consequently, without further assumptions, the
propagation of fast escape may involve the loss of finitely many
levels.

We assume, by increasing $R$ if necessary, that the conclusions of
Lemmas~\ref{lemin} and \ref{lemma-loglog-growth-lemma-1} hold at $R$
for every shifted sequence $\sigma^m\omega$.

\begin{proposition}\label{pro-esc-julia} Let
$j\in\mathbb N_0$, and suppose that $U$ is a Fatou component satisfying
\[
U\cap A_R^j(\{f_\omega^n\}_{n=1}^{\infty})
\neq\varnothing.
\]
Then, for every compact set $K\subset U$, there exists an integer
$p=p(K)\geq1$ such that
\[
K\subset
A_R^{j+p}(\{f_\omega^n\}_{n=1}^{\infty}).
\]
In particular,
\[
U\subset A(\{f_\omega^n\}_{n=1}^{\infty}).
\]
\end{proposition}

\begin{proof}
Choose
\[
z_0\in
U\cap A_R^j(\{f_\omega^n\}_{n=1}^{\infty}).
\]
Then $f_\omega^n(z_0)\to\infty$. By normality and the standard Harnack
inequality,
\[
f_\omega^n\longrightarrow\infty
\]
locally uniformly on $U$.

Let $K\subset U$ be a compact set. Enlarging $K$ if necessary, we may assume that it is
contained in a compact connected subset of $U$ which also contains
$z_0$. For all sufficiently large $n$, the function
\[
z\longmapsto\log|f_\omega^n(z)|
\]
is positive and harmonic on a neighbourhood of this compact set.
Harnack's inequality therefore gives constants $c>1$ and
$N_0\in\mathbb N$ such that
\begin{equation}\label{eq:distortion}
|f_\omega^n(z)|
\geq
|f_\omega^n(z_0)|^{1/c},
\qquad
z\in K,\quad n\geq N_0.
\end{equation}

Fix $q>c$. By Lemma~\ref{lemma-loglog-growth-lemma-1}, applied to
$\sigma^j\omega$, we may choose $p\geq1$ sufficiently large that
\begin{equation}\label{eq:p-choice}
S:=
M_{\sigma^j\omega}^{\,p}(R)
\geq R^q.
\end{equation}
For $n\geq j+p$, the composition rule for iterated maximum moduli gives
\[
M_{\sigma^j\omega}^{\,n-j}(R)
=
M_{\sigma^{j+p}\omega}^{\,n-j-p}(S).
\]
Using \eqref{eq:p-choice}, the monotonicity of the maximum modulus, and
Lemma~\ref{lemin}, we obtain
\begin{align}\label{eq:level-loss}
M_{\sigma^j\omega}^{\,n-j}(R)
&=
M_{\sigma^{j+p}\omega}^{\,n-j-p}(S)
\geq
M_{\sigma^{j+p}\omega}^{\,n-j-p}(R^q)
\geq
\left(
M_{\sigma^{j+p}\omega}^{\,n-j-p}(R)
\right)^q.
\end{align}

Since $z_0\in A_R^j$, it follows from
\eqref{eq:distortion} and \eqref{eq:level-loss} that, for every
$z\in K$ and all sufficiently large $n$,
\[
\begin{aligned}
|f_\omega^n(z)|
&\geq
\left(
M_{\sigma^j\omega}^{\,n-j}(R)
\right)^{1/c}\geq
\left(
M_{\sigma^{j+p}\omega}^{\,n-j-p}(R)
\right)^{q/c}>
M_{\sigma^{j+p}\omega}^{\,n-j-p}(R).
\end{aligned}
\]

It remains to remove the phrase ``for all sufficiently large $n$''.
Suppose that, for some $m\geq j+p$,
\[
|f_\omega^m(z)|
<
M_{\sigma^{j+p}\omega}^{\,m-j-p}(R).
\]
Since $r\mapsto M(r,f_{\omega_k})$ is strictly increasing and
\[
|f_{\omega_k}(w)|
\leq
M(|w|,f_{\omega_k}),
\]
an induction gives
\[
|f_\omega^n(z)|
<
M_{\sigma^{j+p}\omega}^{\,n-j-p}(R),
\qquad n\geq m.
\]
This contradicts the eventual strict inequality obtained above.
Therefore,
\[
K\subset
A_R^{j+p}(\{f_\omega^n\}_{n=1}^{\infty}).
\]
Since every point of $U$ belongs to a compact subset of $U$, we
conclude that
\[
U\subset A(\{f_\omega^n\}_{n=1}^{\infty}).
\]
\end{proof}

Proposition~\ref{pro-esc-julia} shows that fast escape propagates
throughout a Fatou component, but the number of lost levels may depend
on the compact subset under consideration. To recover the classical
one-level conclusion, we impose a comparison condition between
maximum-modulus iterations starting at two consecutive shifts:
\begin{equation}\tag{FG}\label{eq:SG}
\frac{
\log M_{\sigma^j\omega}^{\,n-j}(R)
}{
\log M_{\sigma^{j+1}\omega}^{\,n-j-1}(R)
}
\longrightarrow\infty
\qquad(n\to\infty),
\end{equation}
for every $j\in\mathbb N_0$.

In the autonomous setting, condition \eqref{eq:SG} is automatic, since
\[
\frac{\log M(r,f)}{\log r}\longrightarrow\infty
\qquad(r\to\infty).
\]
For a non-autonomous system, however, the numerator and the
denominator in \eqref{eq:SG} arise from maximum-modulus iterations
starting at different shifts, and the required comparison does not
follow directly from transcendental growth. Hence, this condition is not automatic for arbitrary bounded
affine perturbations, but it holds for a large and natural class of entire
functions. 

We now give a natural sufficient condition under which \eqref{eq:SG} holds
uniformly. Recall first that a transcendental entire function $f$ is called
\emph{log-regular} if, writing
\[
        \phi(t)=\log M(e^t,f),
\]
there exist constants $c>0$ and $t_0>0$ such that
\begin{equation}\label{eqn:logr}
        \frac{\phi'_+(t)}{\phi(t)}\geq \frac{1+c}{t},
        \qquad t\geq t_0,
\end{equation} where \(\phi'_+\) denotes the right derivative. Since $\phi$ is convex, it
is locally absolutely continuous, and integration of \eqref{eqn:logr} gives
\begin{equation}\label{eqn:4.2}
        \phi(st)\geq s^{1+c}\phi(t),
        \qquad t\geq t_0,\quad s\geq 1 .     
\end{equation}
The differential growth condition \eqref{eqn:logr} was introduced by Anderson and Hinkkanen \cite[Theorem 2]{AH98} in connection
with Baker's conjecture; the terminology log-regular was later used by
Sixsmith \cite{Six11} and by Rippon and Stallard \cite[Section 4]{RiS14}.

\begin{lemma}[Log-regularity implies \eqref{eq:SG}]\label{lem:log-regularity}
Let $f$ be a log-regular transcendental entire function, and let $C>1$.
Then there exist constants $R_C>1$ and $c_*\in(0,c)$, depending only on
$f$ and $C$, such that for every $C$-bounded sequence
$\omega=(\omega_n)_{n= 1}^{\infty}$, every $R\geq R_C$, every $j\in\mathbb N_0$,
and every $m\in\mathbb N_0$, we have
\begin{equation}\label{eqn:4.3}
        \frac{\log M_{\sigma^j\omega}^{m+1}(R)}
             {\log M_{\sigma^{j+1}\omega}^{m}(R)}
        \geq
        2^{(1+c_*)^m}.                          
\end{equation}
Consequently, for every fixed $j\in\mathbb N_0$, the comparison condition \eqref{eq:SG} holds
uniformly over all $C$-bounded sequences $\omega$.
\end{lemma}
The proof of Lemma~\ref{lem:log-regularity} follows the
idea of \cite{AH98, Six11, RiS14}, with an additional uniform
comparison between \(f\) and its bounded affine perturbations. To be convenient, we give the detailed proof
to the Appendix.

The condition \eqref{eq:SG} allows us to establish
the existence of fast escaping points in the Julia set.

\begin{theorem}\label{cor-esc-julia}
Let
$\omega=(\omega_n)_{n=1}^{\infty}$ be a $C$-bounded sequence satisfying
\(
\displaystyle\inf_{n\geq1}\Re\lambda_n>\frac12.
\)
Assume in addition that condition \eqref{eq:SG} holds. Then
\[
A(\{f_\omega^n\}_{n=1}^{\infty})
\cap
\mathcal J(\{f_\omega^n\}_{n=1}^{\infty})
\neq\varnothing.
\]
Consequently,
\[
I(\{f_\omega^n\}_{n=1}^{\infty})
\cap
\mathcal J(\{f_\omega^n\}_{n=1}^{\infty})
\neq\varnothing.
\]
\end{theorem}

\begin{proof}
By Theorem~\ref{thm-fast-escaping-nonempty}, choose
\[
z_0\in A(\{f_\omega^n\}_{n=1}^{\infty}).
\]
If $z_0$ belongs to the Julia set, there is nothing to prove.

Suppose that $z_0$ belongs to a Fatou component $U$. We claim that \[
\overline U
\subset
A_R^{j+1}(\{f_\omega^n\}_{n=1}^{\infty}).
\]
There exists some $j\in\mathbb N_0$ such that
$
z_0\in A_R^j(\{f_\omega^n\}_{n=1}^{\infty}).
$

Fix $z_1\in U$. Applying the same Harnack estimate as in the proof  Proposition~\ref{pro-esc-julia}, we obtain constants $c>1$ and
$N_0\in\mathbb N$ such that
\[
|f_{\omega}^n(z_1)|\geq
|f_\omega^n(z_0)|^{1/c},
\qquad n\geq N_0.
\]
Choose $q>c$. By \eqref{eq:SG}, for all sufficiently large $n$,
\[
M_{\sigma^j\omega}^{\,n-j}(R)
>
\left(
M_{\sigma^{j+1}\omega}^{\,n-j-1}(R)
\right)^q.
\]
Since $z_0\in A_R^j$, it follows that
\[
|f_\omega^n(z_1)|
>
M_{\sigma^{j+1}\omega}^{\,n-j-1}(R)
\]
for all sufficiently large $n$.
The same backward-propagation argument used above shows that it indeed  holds for every $n\geq j+1$. Hence
\[
z_1\in
A_R^{j+1}(\{f_\omega^n\}_{n=1}^{\infty}).
\]
Since $z_1\in U$ was arbitrary and noting that $A_R^{j+1}(\{f_\omega^n\}_{n=1}^{\infty}$  is closed,
\[
\overline U
\subset
A_R^{j+1}(\{f_\omega^n\}_{n=1}^{\infty}).
\]

Since
\[
\partial U
\subset
\mathcal J(\{f_\omega^n\}_{n=1}^{\infty}),
\]
every point of $\partial U$ is both fast escaping and contained in the
Julia set. Therefore,
\[
A(\{f_\omega^n\}_{n=1}^{\infty})
\cap
\mathcal J(\{f_\omega^n\}_{n=1}^{\infty})
\neq\varnothing.
\]
Finally,
\[
A(\{f_\omega^n\}_{n=1}^{\infty})
\subset
I(\{f_\omega^n\}_{n=1}^{\infty}),
\]
which gives the conclusion.
\end{proof}
Combining with Lemma \ref{lem:log-regularity}, one can immediately obtain the following.
\begin{corollary}
Let $f$ be a log-regular transcendental entire function, and let
$\omega=(\omega_n)_{n=1}^{\infty}$ be a $C$-bounded sequence satisfying
\(
\displaystyle\inf_{n\geq1}\Re\lambda_n>\frac12.
\)
Then,
\[
        I(\{f_\omega^n\}_{n=1}^\infty)\cap
        J(\{f_\omega^n\}_{n=1}^\infty)\neq\emptyset .
\]
\end{corollary}

\section{Multiply connected Fatou components}\label{sect-baker-theory}
The significance of $I(f)$ is highlighted by its connection to wandering domains, which is an active research area in transcendental dynamics (see \cite{BEFRS22, PaS24, EGPa23, MRW25}).
A famous theorem of Sullivan \cite{Sullivan} states that rational functions do not have
wandering domains. 
Earlier, Baker \cite{Baker76} had shown that the multiply connected Fatou components of transcendental entire
functions must be wandering, and he constructed the first example of entire functions with such wandering domains \cite{Baker63}.
Moreover, Baker \cite{Baker75, Baker84} showed that for any multiply connected Fatou component $U$ of a transcendental entire function $f$, each $U_n:=f^n(U)$ must be bounded and multiply connected, and eventually surrounds the origin $0$. Similarly to periodic domains, wandering domains also lack a canonical definition in non-autonomous iterations; instead, their dynamical behaviour may be analyzed through limiting sets. This section, therefore, examines properties of multiply connected Fatou components and establishes corresponding extensions for non-autonomous iterations.

T\"opfer \cite[Page 67]{Topf} stated that any multiply connected Fatou component is
contained in the escaping set. This result continues to hold in our setting, so we first establish such a result as follows, which also plays an important role in the proof of Theorem \ref{thm-Zheng-annuli} and Theorem \ref{col-escape-unbounded}. 
\begin{theorem}\label{thm-annli}
Let $f$ be a transcendental entire function and $\omega=(\omega_n)_{n=1}^{\infty}$ be a $C$-bounded sequence. Then, any multiply connected Fatou component $U$ must escape under the non-autonomous iteration, that is, $U\subset I(\{f_{\omega}^n\}_{n=1}^{\infty})$.
\end{theorem}

\begin{proof}
Let $\gamma\subset U$ be a Jordan curve not homotopic to a point in $U$. It suffices to show that $f_{\omega}^n\to\infty$ uniformly on $\gamma$, as $n\to\infty$. 

Suppose, to the contrary, that there exists a subsequence $\{f_{\omega}^{n_k}\}_{k=1}^{\infty}$, which converges to some analytic function $g$ on some neighbourhood $V$ of $\gamma$ in $U$. Then, 
$$
\sup_{k}\max_{z\in \gamma}|(f_{\omega}^{n_k})'(z)|\leq M. 
$$ for some constant $M>0$. 
Let $\text{int}(\gamma)$ denote the bounded component of $\mathbb{C}\backslash\gamma$.
By the maximum principle, we have
$$
\sup_{k}\max_{z\in \text{int}(\gamma)}|(f_{\omega}^{n_k})'(z)|\leq M
$$
and hence the spherical area satisfies
\begin{equation}\label{eq-pseudo-fatou}
S(f_{\omega}^{n_k}, \text{int}(\gamma))\leq \frac{M^2}{\pi}\text{Area}(\text{int}(\gamma)). 
\end{equation}
On the other hand, since $\text{int}(\gamma)\cap \mathcal{J}(\{f_{\omega}^n\}_{n=1}^{\infty})\neq\emptyset$, it follows from Theorem \ref{thm-combined}(b), that
$$
\lim_{k\rightarrow\infty}\frac{1}{n_k}\log S(f_{\omega}^{n_k}, \text{int}(\gamma))=\infty,
$$
which contradicts \eqref{eq-pseudo-fatou}. 
\end{proof}
We next show Theorem \ref{col-escape-unbounded}, which is a non-autonomous version of the result by Eremenko \cite[Theorem 3]{Erem89}.

\begin{proof}[Proof of Theorem \ref{col-escape-unbounded}]
    In view of the proof of Theorem \ref{thm:escaping}, we know that $\mathcal{J}(\{f_{\omega}^n\}_{n=1}^{\infty})\subset \overline{I(\{f_{\omega}^n\}_{n=1}^{\infty})}$. If there is a bounded component of $\overline{I(\{f_{\omega}^n\}_{n=1}^{\infty})}$, it must be surrounded by a curve lying in a non-escaping Fatou component $U\subset\mathcal{F}(\{f_{\omega}^n\}_{n=1}^{\infty})$. This implies $U$ is multiply connected. However, by Theorem \ref{thm-annli}, $U\subset I(\{f_{\omega}^n\}_{n=1}^{\infty})$, which is a contradiction. 
\end{proof}

\begin{theorem}\label{thm-winding-number}
 Let $f$ be a transcendental entire function and $\omega=(\omega_n)_{n=1}^{\infty}$ be a $C$-bounded sequence with $\displaystyle\inf_n\Re\lambda_n>\frac12$.
Let $\gamma$ be a positively oriented Jordan curve, which is not null-homotopic in a multiply connected Fatou component $U$ of $\mathcal{F}(\{f_{\omega}^k\}_{k=1}^{\infty})$. Then for any $b\in \mathbb{C}$, $$\lim\limits_{n\rightarrow\infty}n(f_{\omega}^n(\gamma), b)=+\infty,$$
where $n(f_{\omega}^k(\gamma), b)$ denotes the winding number.
\end{theorem}
\begin{proof}
Let $\gamma_n:=f_\omega^n(\gamma)$ and $V:=\operatorname{int}(\gamma)$ be the bounded component of $\mathbb C\setminus\gamma$.
Since $\gamma$ is not null-homotopic in the Fatou component $U$, we have
\[
        V\cap \mathcal{J}(\{f_\omega^n\}_{n=1}^\infty)\neq\emptyset .
\]
By Theorem~\ref{thm-bounded-orbit}(b), we may choose
\[
        z_0\in \mathcal{K}(\{f_\omega^n\}_{n=1}^\infty)\cap V .
\]
In particular,
\(
        R:=\sup_{n\geq 0}|f_\omega^n(z_0)|<\infty .
\)

By Theorem~ \ref{thm-annli}, the component $U$ is escaping. Thus
\(
        \displaystyle\min_{z\in\gamma_n}|z|\longrightarrow \infty .
\)
Consequently, if $(b_n)$ is any bounded sequence in $\mathbb C$, then,
for all sufficiently large $n$, the points $b_n$ and $f_\omega^n(z_0)$
lie in the same bounded complementary component of
$\mathbb C\setminus\gamma_n$. Hence
\[
        n(\gamma_n,b_n)
        =
        n(\gamma_n,f_\omega^n(z_0)).
\]
By the argument principle,
\[
        n(\gamma_n,f_\omega^n(z_0))
        =
        \sum_{z\in V\cap (f_\omega^n)^{-1}(f_\omega^n(z_0))}
        m_z\, n(\gamma,z),
\]
where $m_z$ denotes the multiplicity of $z$ as a
$f_\omega^n(z_0)$-point of $f_\omega^n$. Since $z_0\in V$ and
$n(\gamma,z_0)=1$, this gives
\[
        n(\gamma_n,b_n)>0
\]
for every bounded sequence $(b_n)$ and all sufficiently large $n$.

We next show that $f$ has no finite Picard exceptional value. Suppose,
to the contrary, that $a\in\mathbb C$ is such an exceptional value of
$f$. By Iversen's theorem, $a$ is an asymptotic value of $f$; hence
there exists a curve $\sigma:[0,\infty)\to\mathbb C$ tending to infinity
such that
\[
        f(\sigma(t))\longrightarrow a\qquad (t\to\infty).
\]
Fix $t_0>0$. Since $n(\gamma_n,\sigma(t_0))>0$ for all sufficiently
large $n$, and since $\gamma_n$ tends uniformly to infinity, the tail
$\sigma([t_0,\infty))$ must intersect $\gamma_n$ for all sufficiently
large $n$. Choose
\[
        \zeta_n\in \sigma([t_0,\infty))\cap \gamma_n .
\]
Then $\zeta_n\to\infty$ along the curve $\sigma$, and so
$f(\zeta_n)\to a$. On the other hand,
\[
        f_{\omega_{n+1}}(\zeta_n)\in \gamma_{n+1}.
\]
Therefore Theorem~\ref{thm-annli} gives
\[
        |f_{\omega_{n+1}}(\zeta_n)|\longrightarrow \infty .
\]
This is impossible, since
\[
        f_{\omega_{n+1}}(\zeta_n)
        =
        \lambda_{n+1}f(\zeta_n)+\mu_{n+1}
\]
remains bounded by the $C$-boundedness of $\omega$ and the convergence
$f(\zeta_n)\to a$. Thus $f$ has no finite Picard exceptional value.
Consequently, every affine perturbation $\lambda f+\mu$ with
$\lambda\neq 0$ has no finite Picard exceptional value.

It remains to prove that the winding numbers tend to infinity. Suppose
not. Since we have already shown that $n(\gamma_n,b)>0$ for all large
$n$, there exist an integer $m\geq 1$ and a subsequence $(n_k)$ such
that
\begin{equation}\label{eqn:winding}
        n(\gamma_{n_k},b)=m,\qquad k\geq 1 .              
\end{equation}
Passing to a further subsequence, we may assume that
\[
        \omega_{n_k}\longrightarrow \omega_0=(\lambda_0,\mu_0),
        \qquad \lambda_0\neq 0 .
\]
Then
\[
        f_{\omega_{n_k}}\longrightarrow f_{\omega_0}
\]
locally uniformly on $\mathbb C$. Since $f_{\omega_0}$ has no finite
Picard exceptional value, the equation
\[
        f_{\omega_0}(z)=b
\]
has infinitely many solutions. Choose $m+3$ distinct solutions
$\xi_1,\ldots,\xi_{m+3}$, and choose pairwise disjoint Jordan domains
$D_1,\ldots,D_{m+3}$ with $\xi_s\in D_s$ and
\[
        b\notin f_{\omega_0}(\partial D_s),\qquad
        s=1,\ldots,m+3 .
\]
By Rouch\'e's theorem and the locally uniform convergence
$f_{\omega_{n_k}}\to f_{\omega_0}$, after discarding finitely many terms
we have
\begin{equation}\label{b:preimage}
        b\in f_{\omega_{n_k}}(D_s),
        \qquad s=1,\ldots,m+3,\quad k\geq 1 .              
\end{equation}

By Corollary~\ref{cor-subsequence}, the family
\[
        \{f_\omega^{\,n_k-1}\}_{k=1}^\infty
\]
is not normal on $V$, since $V$ meets the Julia set. We claim that, for
infinitely many $k$, the map $f_\omega^{\,n_k-1}$ has simple islands over
at least $m+1$ of the domains $D_1,\ldots,D_{m+3}$. Indeed, otherwise
there exist at least three of these $m+3$ domains such that each map in this subsequence has no simple island over any one of them.
Ahlfors' three islands theorem would then imply that
this subsequence is normal on $V$, a contradiction.

Choose such a $k$. For at least $m+1$ distinct indices $s$, there exists
a domain $W_s\Subset V$ such that
\[
        f_\omega^{\,n_k-1}:W_s\to D_s
\]
is conformal. By \eqref{b:preimage}, each $D_s$ contains a point mapped to $b$ by
$f_{\omega_{n_k}}$. Hence each corresponding $W_s$ contains at least one
$b$-point of
\[
        f_\omega^{n_k}
        =
        f_{\omega_{n_k}}\circ f_\omega^{\,n_k-1}.
\]
The domains $W_s$ are pairwise disjoint, and therefore the argument
principle gives
\[
        n(\gamma_{n_k},b)\geq m+1,
\]
contradicting \eqref{eqn:winding}. This proves
\[
        n(f_\omega^n(\gamma),b)\to +\infty ,
\]
as required.
\end{proof}

As a consequence, we have the following conclusion.

\begin{corollary}\label{lemma-Picard}
 Assume the hypotheses of Theorem~\ref{thm-winding-number}. Then the following statements hold.
\begin{enumerate}
    \item[(a)] The function $f$, and hence every affine perturbation
    $f_{\omega_n}=\lambda_n f+\mu_n$, has no finite Picard exceptional
    value;
    \item[(b)] for any compact and connected set $K$, every connected component of $f^{-1}(K)$ is bounded, and $f^{-1}(K)$ consists of countably many components.
\end{enumerate}
\end{corollary}

\begin{proof}
The first assertion was proved in the proof of
Theorem~\ref{thm-winding-number}. 

We now prove the second assertion. Suppose, to the contrary, that for some
compact connected set $K$ there is an unbounded connected component
$E$ of $f^{-1}(K)$. Choose a point $z_*\in E$. By Theorem~\ref{thm-winding-number}, applied
with $b=z_*$, we have
\[
        n(f_\omega^n(\gamma),z_*)\neq 0
\]
for all sufficiently large $n$. Since, by Theorem~\ref{thm-annli},
$f_\omega^n(\gamma)$ tends uniformly to infinity, the point $z_*$ lies
in the bounded complementary component of
$\mathbb C\setminus f_\omega^n(\gamma)$ for all large $n$. As $E$ is
connected and unbounded, it follows that
\[
        E\cap f_\omega^n(\gamma)\neq\emptyset
\]
for all sufficiently large $n$. Choose
\[
        \zeta_n\in E\cap f_\omega^n(\gamma).
\]
Then $f(\zeta_n)\in K$. Hence, using the $C$-boundedness of $\omega$,
\[
        |f_{\omega_{n+1}}(\zeta_n)|
        =
        |\lambda_{n+1}f(\zeta_n)+\mu_{n+1}|
        \leq C\max_{w\in K}|w|+C .
\]
On the other hand, since $\zeta_n\in f_\omega^n(\gamma)$, we have
\[
        f_{\omega_{n+1}}(\zeta_n)\in f_\omega^{n+1}(\gamma),
\]
and the latter curves tend uniformly to infinity by Theorem~\ref{thm-annli}. This
is a contradiction. Therefore, every connected component of $f^{-1}(K)$
is bounded. The countability follows from the open mapping theorem.
\end{proof}
By Corollary \ref{lemma-Picard}, the methods in \cite{Bergweiler-Rohde, Herring} immediately yield the following result. We omit the proof, as it follows the same strategy with minor modification.
\begin{theorem}\label{thm-mapping}
 Let $f$ be a transcendental entire function and $\omega=(\omega_n)_{n=1}^{\infty}$ be a $C$-bounded sequence with $\displaystyle\inf_n\Re\lambda_n>\frac12$. Let $U$ be a Fatou component of $\mathcal{F} (\{f_{\omega}^n\}_{n=1}^{\infty})$ and $V$ be the Fatou component of $\mathcal{F} (\{f_{\sigma\omega}^n\}_{n=1}^{\infty})$ which contains $f_{\omega_1}(U)$. Then we have
$$
\sharp (V\backslash f_{\omega_1}(U))\leq 1. 
$$
Moreover, if U is multiply connected, we have $V=f_{\omega_1}(U)$.
\end{theorem}

To prove Theorem \ref{thm-Zheng-annuli}, we further require the following two lemmas.
\begin{lemma}\label{lemma-uniform-sc}
Let $f$ be a transcendental entire function and $\omega=(\omega_n)_{n=1}^{\infty}$ be a $C$-bounded sequence with $\displaystyle\inf_n\Re \lambda_n>\frac12$. If $\mathcal{F}(\{f_{\omega}^n\}_{n=1}^{\infty})$ contains a
 multiply connected Fatou component, then there exists a constant $\hat{C}>0$ such that for any $k\in N$, one can find two distinct points $a_k, b_k\in
  \mathcal{K}(\{f_{\sigma^k\omega}^n\}_{n=1}^{\infty})$ satisfying
$$\frac{1}{\hat{C}} \leq |a_k-b_k|\leq \hat{C}, \quad |a_k|\leq \hat{C}, \quad |b_k|\leq \hat{C}.$$
\end{lemma}
\begin{proof}
By Theorem \ref{thm-bounded-orbit}, there exists
\(z\in K(\{f_\omega^n\}_{n=1}^{\infty})\). Put
\[
        p_k=f_\omega^k(z),\qquad
        R_0=\sup_{k\geq0}|p_k|<\infty .
\]
Choose numbers
\[
        A=C(R_0+C),\qquad B>A .
\]
For each \(k\geq0\), define
\[
        \xi_k=\frac{p_{k+1}-\mu_{k+1}}{\lambda_{k+1}} .
\]
Since \(\omega\) is \(C\)-bounded, we have
\[
        |\xi_k|
        \leq C(|p_{k+1}|+|\mu_{k+1}|)
        \leq C(R_0+C)=A .
\]
Since the sequence $\{f_{\omega}^n\}_{n=1}^{\infty}$ has a 
multiply connected Fatou component, it follows from Corollary \ref{lemma-Picard} that $f^{-1}(\overline{D(0, B)})$ consists of infinitely many components many bounded components.
Choose two distinct components \(U\) and \(V\) of \(f^{-1}(D(0,B))\).
Since these components are bounded, the maps
\[
        f:U\to D(0,B),\qquad f:V\to D(0,B)
\]
are proper and onto. Hence, for each \(k\geq0\), there exist points
\(a_k\in U\) and \(b_k\in V\) such that
\[
        f(a_k)=f(b_k)=\xi_k .
\]
Consequently,
\[
        f_{\omega_{k+1}}(a_k)
        =\lambda_{k+1}f(a_k)+\mu_{k+1}
        =p_{k+1},
\]
and similarly
\[
        f_{\omega_{k+1}}(b_k)=p_{k+1}.
\]
Since \(p_{k+1}\in \mathcal{K}(\{f_{\sigma^{k+1}\omega}^n\}_{n=1}^{\infty})\),
it follows that
\[
        a_k,b_k\in \mathcal{K}(\{f_{\sigma^k\omega}^n\}_{n=1}^{\infty}) .
\]

It remains only to obtain estimates independent of \(k\). Set
\[
        E_U=U\cap f^{-1}(\overline{D(0,A)}),
        \qquad
        E_V=V\cap f^{-1}(\overline{D(0,A)}).
\]
Since \(\overline{D(0,A)}\subset D(0,B)\), the sets \(E_U\) and \(E_V\)
are compact subsets of \(U\) and \(V\), respectively. They are disjoint,
and hence
\[
        \delta:=\operatorname{dist}(E_U,E_V)>0 .
\]
Moreover,
\[
        M:=\max\{|z|:z\in E_U\cup E_V\}<\infty .
\]
Because \(|\xi_k|\leq A\), the points \(a_k\) and \(b_k\) constructed
above belong to \(E_U\) and \(E_V\), respectively. Therefore
\[
        |a_k-b_k|\geq \delta,
        \qquad
        |a_k|\leq M,\qquad |b_k|\leq M,
\]
and also
\[
        |a_k-b_k|\leq 2M .
\]
Taking
\[
        \widehat C=\max\left\{2M,\frac1\delta,1\right\},
\]
we obtain
\[
        \frac1{\widehat C}\leq |a_k-b_k|\leq \widehat C,
        \qquad
        |a_k|\leq \widehat C,\qquad |b_k|\leq \widehat C .
\]
This proves the lemma.

\end{proof}

\begin{lemma}[\cite{McM91, CT184}]\label{lem-round-annulus}
Let \( A \subset \mathbb{C} \) be an annulus with \(\text{mod } A > \frac{5 \log 2}{2\pi}\) and let \( z_0 \) be a point in the bounded component of \( \mathbb{C} \setminus A \). Then there exists an annulus \( A(z_0; r_1, r_2)=\{z: r_1<|z-z_0|<r_2\} \) contained in \( A \) such that
\[
\text{mod } A(z_0; r_1, r_2) \geq \text{mod } A - \frac{5 \log 2}{2\pi}.
\]
\end{lemma}

Now, we are ready to show the non-autonomous version (Theorem \ref{thm-Zheng-annuli}) of Zheng's large annuli theorem.

\begin{proof}[Proof of Theorem \ref{thm-Zheng-annuli}]
Let $\gamma$ be a positively oriented Jordan curve in $U$ that is not homotopic to a point in $U$. Define $\gamma_n=f_{\omega}^n(\gamma)\subset U_n$ and $a_n=n(\gamma_n, 0)$. It is known from Theorem \ref{thm-annli} and \ref{thm-winding-number} that
$$
\lim_{n\rightarrow\infty}\inf_{z\in \gamma_n}|z|=\infty, \lim_{n\rightarrow\infty}a_n=\infty. 
$$
Now, we decompose $\gamma_n=f_{\omega}^n(\gamma)$ into $a_n$ sub-curves $\gamma^{(1)}, \dots, \gamma^{(a_n)}$ such that
$$
n(\gamma^{(i)}, 0)=n(\gamma^{(i)}, u_n)=n(\gamma^{(i)}, v_n)=1,
$$
where $u_n, v_n \in \mathcal{K}(\{f_{\sigma^n\omega}^k\}_{k=1}^{\infty})$ satisfy
$|u_n-v_n|\geq \delta$ 
for some absolutely constant $\delta>0$. 
Let $\ell_U(\gamma)$ be the hyperbolic length of a curve $\gamma$ in $U$. Here, the existence of $u_n$ and $v_n$ follows from Lemma \ref{lemma-uniform-sc} directly.
Then
$$\ell_{U_n}(\gamma_n)=\sum_{i=1}^{a_n}\ell_{U_n}(\gamma^{(i)}),$$
and
$$
\lim_{n\rightarrow\infty}\min_{1\leq i\leq a_n}\ell_{U_n}(\gamma^{(i)})=0. 
$$
Let $d_n$ be the minimal integer such that
$$\ell_{U_n}(\gamma^{(d_n)})=\displaystyle\min_{1\leq i\leq a_n}\ell_{U_n}(\gamma^{(i)}).$$ Then, 
there exists a hyperbolic geodesic  $\tilde{\gamma}^{(d_n)}$, homotopic to $\gamma^{(d_n)}$, such that
$$
\ell_{U_n}(\tilde{\gamma}^{(d_n)})\leq \ell_{U_n}(\gamma^{(d_n)}).
$$
By the Schwarz-Pick lemma, we know that
$$
l_n:=\ell_{\mathbb{C}\backslash\{u_n, v_n\}}(\tilde{\gamma}^{(d_n)})\leq \ell_{U_n}(\tilde{\gamma}^{(d_n)}). 
$$
It follows from Collar's lemma \cite{Rand79, DH1993} and Lemma \ref{lem-round-annulus} that there exists a closed annulus 
$$\overline{A(u_n; r_n, R_n)}=\{z: r_n\leq |z-u_n|\leq R_n\}$$
in $U_n$, and hence
in $\mathbb{C}\backslash\{u_n, v_n\}$ with modulus satisfying
$$\mod A(u_n; r_n, R_n)\geq \left(\frac{\pi}{l_n}-1\right)$$
for some 
which tends to infinity as $l_n\to 0$. 
Therefore,
$$
R_n\geq r_n \exp\left(\frac{2\pi^2}{l_n}-2\pi\right).
$$
Note that for large $n$, we have $r_n\geq \delta$, so
$$
R_n\geq \delta \exp\left(\frac{2\pi^2}{l_n}-2\pi\right).
$$
Denote $M=\displaystyle\sup_{n\in \mathbb{N}}\max\{|u_n|, |v_n|\}$. Then, we can easily see that 
$$U_n\supset A(u_n;r_n, R_n)\supset A(0; r_n+M, R_n-M).$$
Since $\displaystyle\lim_{n\rightarrow\infty}\frac{R_n-M}{r_n+M}=\infty$, the conclusion follows. 
\end{proof}
In the autonomous setting, Zheng \cite{Zheng06} crucially relied on the Nevanlinna theory to prove Corollary \ref{cor-zheng-non} for the autonomous case. We now prove Corollary \ref{cor-zheng-non} from the perspective of the hyperbolic metric, inspired by Bergweiler \cite[Proposition 4.1]{bergweiler-pcaking}.

\begin{proof}[Proof of Corollary \ref{cor-zheng-non}]
Assume that $\{f_{\omega}^n\}_{n=1}^{\infty}$ has a multiply connected Fatou component $U$.  Let $U_n=f_{\omega}^{n}(U)$ for each $n\in \mathbb{N}$.
By Theorem \ref{thm-Zheng-annuli}, there exist two sequences
$(r_n)_{n=1}^{\infty}$ and $(R_n)_{n=1}^{\infty}$ tending to infinity such that $\lim\limits_{n\rightarrow\infty}R_n/r_n=\infty$ and 
$U_n$ contains the annulus $A(0; r_n, R_n)$ for each $n$.
Define $s_n=\sqrt{r_nR_n}$ and $t_n=2s_n$.

Here, we recall some fundamental results in hyperbolic geometry (for details, see \cite{Beardon-Minda}).  
The hyperbolic density $\rho_{A(0; r, R)}(z)$ on $A(0; r, R)$ is given by 
$$
\rho_{A(0; r, R)}(z)=\frac{\pi}{|z|\log \frac{R}{r}
\sin\left(\frac{\pi\log\frac{R}{|z|}}{\log \frac{R}{r}}\right)}
$$
and the density $\rho_{\mathbb{C}\backslash\{0, 1\}}(z)$ satisfies
$$
\rho_{\mathbb{C}\backslash\{0, 1\}}(z)\geq \frac{1}{|z||\log |z||+k},
$$
where $k=\frac{\Gamma(\frac{1}{4})^4}{4\pi^2}$. Moreover, the unique closed geodesic of $A(0, r, R)$ is $|z|=\sqrt{rR}$, with hyperbolic length $\frac{2\pi^2}{\log \frac{R}{r}}$.

Denote $A=A(0; r, R)$, $A_n=A(0, r_n, R_n)$ for simplicity. For any $z\in A$ with $|z|=\rho\geq\sqrt{rR}$, using the inequality $\sin x\geq \frac{2x}{\pi}\ (x\in (0, \frac{\pi}{2}))$, we derive
$$
\rho_{A}(z)\leq \frac{\pi}{\frac{2}{\pi}\rho\log\frac{R}{r}
\frac{\pi\log\frac{R}
{|\rho|}}{\log \frac{R}{r}}}=\frac{\pi}{2}\frac{1}{\rho (\log R-\log \rho)}.$$
Choose $a_n$ and $b_n$ such that
$$
|f_{\omega_{n+1}}(a_n)|=\min_{|z|=s_n}|f_{\omega_{n+1}}(z)|, \quad |f_{\omega_{n+1}}(b_n)|=\max_{|z|=t_n}|f_{\omega_{n+1}}(z)|
$$
and
$|a_n|=s_n$, $|b_n|=t_n$.
By the Schwarz lemma, we have
$$
d_{U_{n+1}}(f_{\omega_{n+1}}(a_n), f_{\omega_{n+1}}(b_n))\leq d_{A_n}(a_n, b_n).
$$
On the one hand, since
$$
d_{A_n}(a_n, b_n)\leq \ell_{A_n}(\gamma_n)+\frac{\pi}{2}
\int_{s_n}^{t_n}\frac{d\rho}{\rho\log (R/\rho)},
$$
where $\gamma_n$ is the unique closed geodesic in $A_n$, it follows that
$$
d_{A_n}(a_n, b_n)\leq \frac{2\pi^2}{\log \frac{R_n}{r_n}}
+\frac{\pi\log 2}{2(\log R_n-\log 2s_n)}.
$$
By Lemma \ref{lemma-uniform-sc}, there exist two sequences $\{u_n\}$ and $\{v_n\}$ in $\mathcal{K}(\{f_{\sigma^n\omega}^{k}\}_{k=1}^{\infty})$ such that for each $n$,
$$
\max\{|u_n|, |v_n|\}\leq C  \ \text{and} \ |u_n-v_n|\geq  \frac{1}{C}
$$
for some constant $C>0$.

As $U_n \subset V_n=\mathbb{C}\backslash \{u_n, v_n\}$, set $\phi_n(z)=\dfrac{z-u_n}{v_n-u_n}$, we have
$$
\rho_{V_n}(z)=\rho_{\mathbb{C}\backslash \{0, 1\}}(\phi_n(z))|\phi_n'(z)|\geq\frac{1}{|z-u_n||\log |\frac{z-u_n}{u_n-v_n}||+k}.
$$
Thus, there exist $R_0>0$ and $C'>0$ (independent of $n$) such that for all $z\in U_{n}$
with $|z|\geq R_0$, 
$$
\rho_{U_n}(z)\geq \rho_{V_n}(z)\geq \frac{C'}{|z|\log |z|}.
$$
On the other hand, we have
\begin{align*}
d_{U_{n+1}}(f_{\omega_{n+1}}(a_n), f_{\omega_{n+1}}(b_n))
&\geq \int_{|f_{\omega_{n+1}}(a_n)|}^{|f_{\omega_{n+1}}(b_n)|}\frac{C}{t\log t} dt=C\log \frac{\log |f_{\omega_{n+1}}(b_n)|}{\log  |f_{\omega_{n+1}}(a_n)|}\\
&\geq C\log\frac{\log M(2s_n, f_{\omega_{n+1}}) }{\log M(s_n, f_{\omega_{n+1}})}.
\end{align*}
and hence, 
$$C\log\frac{\log M(2s_n, f_{\omega_{n+1}}) }{\log M(s_n, f_{\omega_{n+1}})}\leq \frac{2\pi^2}{\log \frac{R_n}{r_n}}
+\frac{\pi\log 2}{2(\log R_n-\log 2s_n)}\to 0,\ n\to\infty.$$
Therefore, we have
$$
\lim_{n\rightarrow\infty}\frac{\log M(2s_n, f_{\omega_{n+1}})}{\log M(s_n, f_{\omega_{n+1}})}=1,
$$
which implies that
$$
\liminf_{r\rightarrow\infty}\frac{\log M(2r, f)}{\log M(r, f)}=1. 
$$
leading to a contradiction. 
\end{proof}

\section{Examples of multiply connected Fatou components}\label{sec:6}

In this section we construct bounded additive perturbations for which
multiply connected Fatou components occur. The construction is based on
Baker's classical example \cite{Baker63}, with estimates chosen uniformly
with respect to the perturbations.

Fix \(R_1\geq 16\) and define
\[
        R_{n+1}=R_n^2\prod_{k=1}^{n}\left(1+\frac{R_n}{R_k}\right),
        \qquad n\geq 1.
\]
Set
\[
        f(z)=z^2\prod_{k=1}^{\infty}\left(1+\frac{z}{R_k}\right).
\]
As in Baker's construction, this product defines a transcendental entire
function. Put
\[
        M=\prod_{k=1}^{\infty}\left(1+\frac1{R_k}\right),
\]
and let \((\mu_i)_{i\geq1}\) satisfy
\[
        |\mu_i|<\frac1{12M}.
\]
We consider the non-autonomous sequence
\[
        f_{\omega_i}(z)=f(z)+\mu_i,\qquad \omega_i=(1,\mu_i).
\]
For \(m\geq1\), write
\[
        A_m=A\left(0;4R_m,\frac{R_{m+1}}4\right),
        \qquad
        B=D\left(0,\frac1{2M}\right).
\]

\begin{lemma}\label{lem:disk}
The following estimates hold.
\begin{enumerate}
\item \(R_{n+1}\geq 2R_n^2\) for all \(n\geq1\), and
\[
        \sum_{k=N+1}^{\infty}\frac{R_N}{R_k}<\frac2{R_N},
        \qquad N\geq1.
\]
\item If \(0\leq r\leq R_N/4\), then
\[
        \prod_{k=N+1}^{\infty}\left(1+\frac r{R_k}\right)<2,
        \qquad
        \prod_{k=N+1}^{\infty}\left(1-\frac r{R_k}\right)>\frac12 .
\]
\item For every \(i\geq1\),
\[
        f_{\omega_i}(B)\subset D\left(0,\frac1{3M}\right)\subset B.
\]
\end{enumerate}
\end{lemma}

\begin{proof}
(i): Since the factor with \(k=n\) in the definition of \(R_{n+1}\) is \(2\), we
have \(R_{n+1}\geq2R_n^2\). Hence \(R_{N+\ell}\geq R_N^{2^\ell}\), and
\[
        \sum_{k=N+1}^{\infty}\frac{R_N}{R_k}
        \leq \sum_{\ell=1}^{\infty}R_N^{1-2^\ell}
        \leq \sum_{\ell=1}^{\infty}R_N^{-\ell}
        <\frac2{R_N}.
\]

(ii): If \(0\le r\le R_N/4\), then
\[
        \sum_{k=N+1}^{\infty}\frac r{R_k}
        \leq \frac14\sum_{k=N+1}^{\infty}\frac{R_N}{R_k}
        <\frac1{2R_N}\leq \frac1{32}.
\]
The first estimate follows from \(1+x\leq e^x\), and the second one
from \(\prod(1-x_k)\geq 1-\sum x_k\).

(ii): If \(z\in B\), then
\[
        |f(z)|\leq M|z|^2<\frac1{4M}.
\]
Thus
\[
        |f_{\omega_i}(z)|\leq |f(z)|+|\mu_i|
        <\frac1{4M}+\frac1{12M}=\frac1{3M}<\frac1{2M}.
\]
\end{proof}

\begin{proposition}\label{prop:onestep}
For every \(m\geq1\) and every \(i\geq1\),
\[
        f_{\omega_i}(A_m)\subset A_{m+1}.
\]
Consequently,
\[
        f_\omega^n(A_1)\subset A_{n+1},\qquad n\geq0,
\]
and \(f_\omega^n\to\infty\) locally uniformly on \(A_1\).
\end{proposition}

\begin{proof}
Let \(r=|z|\) and suppose \(4R_m<r<R_{m+1}/4\). For the upper bound,
\[
 |f(z)|\leq
 r^2\prod_{k=1}^{m+1}\left(1+\frac r{R_k}\right)
 \prod_{k=m+2}^{\infty}\left(1+\frac r{R_k}\right).
\]
Since \(r<R_{m+1}\), the finite product is bounded by replacing \(r\) with
\(R_{m+1}\), and the definition of \(R_{m+2}\) gives
\[
 r^2\prod_{k=1}^{m+1}\left(1+\frac r{R_k}\right)
 \leq \left(\frac r{R_{m+1}}\right)^2 R_{m+2}
 <\frac{R_{m+2}}{16}.
\]
By Lemma \ref{lem:disk}, the tail product is \(<2\). Hence
\[
        |f(z)|<\frac{R_{m+2}}8,
        \qquad
        |f_{\omega_i}(z)|<\frac{R_{m+2}}4.
\]

For the lower bound, we use
\[
        \left|1+\frac z{R_k}\right|\geq \frac r{R_k}-1
        \quad (1\leq k\leq m),
        \qquad
        \left|1+\frac z{R_k}\right|\geq 1-\frac r{R_k}
        \quad (k\geq m+1).
\]
Put \(s=r/R_m>4\) and \(x_k=R_m/R_k\geq1\). Then
\[
        \frac{s x_k-1}{1+x_k}\geq \frac{s-1}{2}>\frac32,
\]
and therefore, by Lemma \ref{lem:disk}(ii) and \(1-r/R_{m+1}>3/4\), we have
\[
      |f(z)|\ge  r^2\prod_{k=1}^{m}\left(\frac r{R_k}-1\right)\prod_{k=m+1}^{\infty}\left(1-\frac r{R_k}\right)
        >16\left(\frac32\right)^m R_{m+1}\cdot\frac38
 \geq6R_{m+1}.
\]
As \(|\mu_i|<1/(12M)<2R_{m+1}\), it follows that
\[
        |f_{\omega_i}(z)|>4R_{m+1}.
\]
Hence \(f_{\omega_i}(z)\in A_{m+1}\). The remaining assertions follow by
iteration, since \(R_n\to\infty\).
\end{proof}

\begin{theorem}[Non-autonomous multiply connected Fatou component]
\label{thm:baker}\label{prop:fatouannuli}\label{prop:bounded}
Let \(U_m\) be the component of
\(
        \mathcal F\left(\{f_{\sigma^{m-1}\omega}^{n}\}_{n=1}^{\infty}\right)
\)
which contains \(A_m\). Then, each \(U_m\) is multiply connected, and for every \(m\geq1\),
\[
        f_{\omega_m}(U_m)\subset U_{m+1}.
\]
\end{theorem}

\begin{proof}
By Proposition \ref{prop:onestep}, for every \(m\geq1\),
\[
        f_{\sigma^{m-1}\omega}^{n}(A_m)\subset A_{m+n},
        \qquad n\geq0.
\]
Since \(A_{m+n}\to\infty\), the iterates tend to infinity locally uniformly
on \(A_m\). Hence \(A_m\) is contained in the corresponding Fatou set. On the
other hand, Lemma \ref{lem:disk} gives
\[
        f_{\sigma^{m-1}\omega}^{n}(B)\subset B,\qquad n\geq0,
\]
so \(B\) is also contained in the same fibered Fatou set.

Lemma \ref{lemma-mapping-property} gives
\[
        f_{\omega_m}(U_m)\subset
        \mathcal F\left(\{f_{\sigma^m\omega}^{n}\}_{n=1}^{\infty}\right).
\]
Since \(A_m\subset U_m\) and \(f_{\omega_m}(A_m)\subset A_{m+1}\subset
U_{m+1}\), the connected set \(f_{\omega_m}(U_m)\) intersects \(U_{m+1}\).
Thus \(f_{\omega_m}(U_m)\subset U_{m+1}\).

It remains to prove that \(U_m\) is multiply connected. Choose a circle
\[
        \Gamma_m=\{|z|=\rho_m\}\subset A_m.
\]
If \(U_m\) were simply connected, then the disk bounded by \(\Gamma_m\) would
be contained in \(U_m\). Since \(\rho_m>4R_m\geq64\) and \(1/(2M)<1\), this
would imply \(B\subset U_m\). Hence \(A_m\) and \(B\) would lie in the same
Fatou component. This is impossible, since the iterates tend to infinity
locally uniformly on \(A_m\), whereas they remain bounded on \(B\). Therefore
\(U_m\) is multiply connected.
\end{proof}

\section{Appendix}\label{sec:Appendix}
In this appendix, we collect several auxiliary proofs which were used earlier in the paper but whose details are somewhat independent of the main line of argument. 

 \medskip
\noindent\textbf{Weak invariance of fibered Fatou and Julia sets.}
\begin{proof}[Proof of Lemma \ref{lemma-mapping-property}]
 For any \( w_0 \in \mathcal{F}(\{f_{\sigma^m\omega}^n\}_{n=1}^{\infty})\), the family of holomorphic functions \(\{f_{\sigma^m\omega}^n\}_{n=1}^\infty\) is normal on some neighbourhood of \(w_0\). Consequently, for any \(\varepsilon > 0\), there exists \(r_0\) sufficiently small such that for all \(z_1, z_2 \in D(w_0, 2r_0)\),
\[
\rho(f_{\sigma^m\omega}^n(z_1), f_{\sigma^m\omega}^n(z_2)) < \varepsilon,
\]
where \(\rho(w_1, w_2)\) denotes the spherical distance between \(w_1\) and \(w_2\). Define \(w_k := f_{\sigma^m\omega}^k(w_0)\). We claim that for any open set \(U\) satisfying \(w_k \in U \subset f_{\sigma^m\omega}^k(D(w_0, r_0))\), the family \(\{f_{\sigma^{k+m} \omega}^n\}_{n\in\N}\) is normal on \(U\). To establish this, it suffices to show that for any \(u, v \in U\),
\[
\rho(f_{\sigma^{k+m} \omega}^n(u), f_{\sigma^{k+m} \omega}^n(v)) < \varepsilon.
\]

Since \(U \subset f_{\sigma^m\omega}^k(D(w_0, r_0))\), there exist \(\hat{u}, \hat{v} \in D(w_0, r_0)\) such that 
\[f_{\sigma^m\omega}^k(\hat{u}) = u\quad \text{and} f_{\sigma^m\omega}^k(\hat{v}) = v.\] Then
\[
\rho(f_{\sigma^{k+m} \omega}^n(u), f_{\sigma^{k+m} \omega}^n(v))
= \rho(f_{\sigma^{k+m} \omega}^n(f_{\sigma^m\omega}^k(\hat{u})), f_{\sigma^{k+m} \omega}^n(f_{\sigma^m\omega}^k(\hat{v})))
= \rho(f_{\sigma^m\omega}^{n+k}(\hat{u}), f_{\sigma^m\omega}^{n+k}(\hat{v}))
< \varepsilon.
\]

Now, take any \(z \in \mathcal{J}(\{f_{\sigma^m\omega}^n\}_{n=1}^{\infty})\). If \(\{f_{\sigma^{k+m} \omega}^n\}_{n\in\N}\) were equicontinuous on some neighbourhood of \(f_{\sigma^m\omega}^k(z)\) with respect to the spherical metric, then, because \(f_{\sigma^m\omega}^{n+k} = f_{\sigma^{k+m} \omega}^n \circ f_{\sigma^m\omega}^k\), the family \(\{f_\omega^n\}_{n=1}^\infty\) would be equicontinuous on some neighbourhood of \(z\), contradicting \(z \in \mathcal{J}(\{f_{\sigma^m\omega}^n\}_{n=1}^{\infty})\). Hence
$$
f_{\sigma^m\omega}^k(\mathcal{F}(\{f_{\sigma^m\omega}^n\}_{n=1}^{\infty}))\subset 
\mathcal{F}(\{f_{\sigma^{k+m}\omega}^n\}_{n=1}^{\infty}),
\quad 
f_{\sigma^m\omega}^k(\mathcal{J}(\{f_{\sigma^m\omega}^n\}_{n=1}^{\infty}))\subset 
\mathcal{J}(\{f_{\sigma^{k+m}\omega}^n\}_{n=1}^{\infty}),
$$

By the definition of the fibered Fatou/Julia set, it is not hard to see that 
$$
(f_{\sigma^m\omega}^k)^{-1}(\mathcal{F}(\{f_{\sigma^{k+m}\omega}^n\}_{n=1}^{\infty}))\subset
\mathcal{F}(\{f_{\sigma^m\omega}^n\}_{n=1}^{\infty}),
\quad 
(f_{\omega}^k)^{-1}(\mathcal{J}(\{f_{\sigma^{k+m}\omega}^n\}_{n=1}^{\infty}))\subset 
\mathcal{J}(\{f_{\sigma^m\omega}^n\}_{n=1}^{\infty}).$$ On the other hand, we have already shown that \[
f_{\sigma^m\omega}^k(\mathcal{F}(\{f_{\sigma^m\omega}^n\}_{n=1}^{\infty})) \subset \mathcal{F}(\{f_{\sigma^{k+m}\omega}^n\}_{n=1}^{\infty}), \quad
f_{\sigma^m\omega}^k(\mathcal{J}(\{f_{\sigma^m\omega}^n\}_{n=1}^{\infty})) \subset \mathcal{J}(\{f_{\sigma^{k+m}\omega}^n\}_{n=1}^{\infty}).
\] Therefore, we obtain $$
(f_{\sigma^m\omega}^k)^{-1}(\mathcal{F}(\{f_{\sigma^{k+m}\omega}^n\}_{n=1}^{\infty}))=
\mathcal{F}(\{f_{\sigma^m\omega}^n\}_{n=1}^{\infty}),
\quad 
(f_{\sigma^m\omega}^k)^{-1}(\mathcal{J}(\{f_{\sigma^{k+m}\omega}^n\}_{n=1}^{\infty}))= 
\mathcal{J}(\{f_{\sigma^m\omega}^n\}_{n=1}^{\infty}).$$
\end{proof}

\medskip
\noindent\textbf{An unbounded perturbation example.}

We now prove Example \ref{example}. This example shows that the boundedness assumption on the parameter sequence in Corollary \ref{cor-Julia} cannot be removed.
\begin{proof}[Proof of Example \ref{example}]
We begin by selecting an increasing sequence $\{r_n\}_{n=1}^{\infty}$ such that $\displaystyle\lim_{n\rightarrow\infty}r_n=\infty$. 
Recall that $M(r, f)=\max_{|z|=r}|f(z)|, r>0$ and set $\mu_1=0$.
For $n\geq 2$, define $\mu_n$ inductively by $$\mu_n=M(M_{\omega}^{n-1}(r_{n-1}),f)+r_n,$$ where $M_{\omega}^{k}(R)=M(M_{\omega}^{k-1}(R), f_{\omega_k}),$ for $k\geq 1$ and $M^0_{\omega}(R)=R$. 

We claim that for any $z\in \mathbb{C}$,
$$
\lim_{n\rightarrow\infty}f_{\omega}^{n}(z)=\infty. 
$$
To verify this, consider $z\in D(0, r_n)$. Then
$$
|f_{\omega}^{n+1}(z)|=|f(f_{\omega}^{n}(z))+\mu_{n+1}|
\geq \mu_{n+1}-M(M_{\omega}^{n}(r_{n}), f)=r_{n+1},
$$
which implies
$$\lim_{n\rightarrow\infty}|f_{\omega}^n(z)|=\infty.$$
\end{proof}

\medskip
\noindent\textbf{The non-autonomous Eremenko--Rippon--Stallard construction.}

We turn to the proof of Lemma \ref{lemma-non-autonomous-Eremenko-point}. We first recall the annular covering theorem of Eremenko and Rippon--Stallard used in the proof. 
\begin{theorem}[\cite{Erem89, RiS12}]\label{thm RS2.4}
Let $f$ be a transcendental entire function, and let $K >1$ and $\varepsilon > 0$. There
exists $r_0>0$ 
such that for any $r>r_0$, 
$$f(A(0; r, (1+\varepsilon)r)\supset A\left(0; \frac{1}{K}M(r,f),KM(r,f)\right).$$
\end{theorem}

\begin{proof}[Proof of Lemma \ref{lemma-non-autonomous-Eremenko-point}]
We use a similar method in \cite[Theorem 2.5]{RiS12} and \cite[Theorem 1]{Erem89}. 
Recall that
        $f_{\omega_j}(z)=\lambda_j f(z)+\mu_j,\ j\geq 1,$
where $1/C<|\lambda_j|<C$ and $|\mu_j|<C$. Fix a number
$K>1+\varepsilon$. By Theorem \ref{thm RS2.4}, there exists $r_0>0$ such that, for all
$r>r_0$,
\[
        f\bigl(A(0;r,(1+\varepsilon)r)\bigr)
        \supset
        A\left(0;\frac{1}{K}M(r,f),K M(r,f)\right).
\]
Let
\[
        M_j(r):=M(r,f_{\omega_j}) .
\]
We claim that, after increasing $r_0$, if necessary, for every $j\geq 1$
and every $r>r_0$,
\begin{equation}\label{eqn:acover}
        f_{\omega_j}\bigl(A(0;r,(1+\varepsilon)r)\bigr)
        \supset
        A\bigl(0;M_j(r),(1+\varepsilon)M_j(r)\bigr).       \tag{*}
\end{equation}
Indeed, let $w$ satisfy
\[
        M_j(r)< |w| < (1+\varepsilon)M_j(r)
\]
and set
\[
        u=\frac{w-\mu_j}{\lambda_j}.
\]
Since
\[
        |\lambda_j|M(r,f)-C
        \leq M_j(r)
        \leq |\lambda_j|M(r,f)+C,
\]
we have
\[
        |u|
        \geq \frac{M_j(r)-C}{|\lambda_j|}
        \geq M(r,f)-2C^2
        > \frac{1}{K}M(r,f)
\]
for all sufficiently large $r$ and all $j\ge 1$. Similarly,
\[
        |u|
        \leq \frac{(1+\varepsilon)M_j(r)+C}{|\lambda_j|}
        \leq (1+\varepsilon)M(r,f)+C\bigl((1+\varepsilon)C+C\bigr)
        < K M(r,f).
\]
Hence $$u\in A\left(0;\frac{1}{K}M(r,f),K M(r,f)\right) \subset f(A(0;r,(1+\varepsilon)r)).$$ Thus, there exists
$z\in A(0;r,(1+\varepsilon)r)$ such that $f(z)=u$, and therefore
$f_{\omega_j}(z)=w$. This proves \eqref{eqn:acover}.

Finally, increase $R_*$ so that $R_*>r_0$ and
\[
        M(r,f_{\omega_j})>r,\qquad r\geq R_*,\quad j\geq 1.
\]
This is possible because $f$ is transcendental and the sequence is
$C$-bounded. Fix $R>R_*$ and define
\[
        R_0=R,\qquad R_n=M_\omega^n(R)
        =M(R_{n-1},f_{\omega_n}),\qquad n\geq 1 .
\]
Then $R_n>R_{n-1}>R_0$ for all $n\geq 1$. By \eqref{eqn:acover},
\[
        f_{\omega_n}\bigl(A(0;R_{n-1},(1+\varepsilon)R_{n-1})\bigr)
        \supset
        A(0;R_n,(1+\varepsilon)R_n),\qquad n\geq 1 .
\]
For $N\geq 1$, choose a point in
$A(0;R_N,(1+\varepsilon)R_N)$ and pull it back successively by the above
covering relations. This gives a point $z_N$ with
\[
        R\leq |z_N|\leq (1+\varepsilon)R
\]
such that
\[
        R_n\leq |f_\omega^n(z_N)|\leq (1+\varepsilon)R_n,
        \qquad 1\leq n\leq N .
\]
The compactness of the closed annulus
$\{z:R\leq |z|\leq (1+\varepsilon)R\}$ yields a convergent subsequence
$z_{N_k}\to z_0$. Passing to the limit for each fixed $n$ gives
\[
        |f_\omega^n(z_0)|\geq R_n=M_\omega^n(R),\qquad n\geq 1.
\]
Since $|z_0|\leq (1+\varepsilon)R$, the maximum principle gives
\[
        M((1+\varepsilon)R,f_\omega^n)\geq |f_\omega^n(z_0)|
        \geq M_\omega^n(R),
\]
as required.
\end{proof}

\medskip
\noindent\textbf{Log-regularity and the comparison condition \eqref{eq:SG}.}

We now prove Lemma~\ref{lem:log-regularity}. The proof follows the growth
idea of Anderson and Hinkkanen, with an additional uniform comparison between
\(f\) and its bounded affine perturbations.
    \begin{proof}[Proof of Lemma \ref{lem:log-regularity}]
We define
\[
        \psi_k(t)
        =\log M(e^t,f_{\omega_k}).
\]
The $C$-boundedness assumptions imply
\begin{equation}\label{eqn:4.4}
        C^{-1}M(r,f)-C\leq M(r, f_{\omega_k})\leq C M(r,f)+C,
        \qquad k\geq 1 .
\end{equation}
Since $M(e^t,f)\to\infty$ as $t\to\infty$, after increasing $t_0$, if
necessary, we have
\[
        \frac{1}{2C}M(e^t,f)\leq M(e^t, f_{\omega_k})\leq 2C M(e^t,f),
        \qquad t\geq t_0,\quad k\geq 1 .
\]
Thus, with
\(
        D_C:=\log(2C),
\)
we obtain the uniform estimate
\begin{equation}\label{eqn:4.5}
        |\psi_k(t)-\phi(t)|\leq D_C,
        \qquad t\geq t_0,\quad k\geq 1 .           
\end{equation}

Fix $c_*\in(0,c)$, for instance $c_*=c/2$. Set
\[
        \delta
        :=
        \inf_{s\geq 2}
        \frac{s^{1+c}-s^{1+c_*}}{s^{1+c}+1}.
\]
Since $c_*<c$, the function $\dfrac{s^{1+c}-s^{1+c_*}}{s^{1+c}+1}$ is positive on
$[2,\infty)$ and tends to $1$ as $s\to\infty$. Hence $\delta>0$.
Increasing $t_0$ again, if necessary, we may assume that
\begin{equation}\label{eqn:4.6}
        \psi_k(t)\geq \frac{D_C}{\delta},
        \qquad t\geq t_0,\quad k\geq 1 .        
\end{equation}
For $t\geq t_0$ and $s\geq 2$, inequalities \eqref{eqn:4.2}, \eqref{eqn:4.5}, and
\eqref{eqn:4.6} give
\begin{equation*}\label{eqn:4.7}
\begin{aligned}
        \psi_k(st)
        &\geq \phi(st)-D_C \geq s^{1+c}\phi(t)-D_C   \\                     
        &\geq s^{1+c}\psi_k(t)-(s^{1+c}+1)D_C\geq s^{1+c_*}\psi_k(t).
\end{aligned}                                                  
\end{equation*}
Thus every affine fiber satisfies the uniform weakened log-regularity
estimate
\begin{equation}\label{eqn:4.8}
        \psi_k(st)\geq s^{1+c_*}\psi_k(t),
        \qquad t\geq t_0,\quad s\geq 2,\quad k\geq 1 .     
\end{equation}

Since $f$ is transcendental entire, $M(r,f)/r^2\to\infty$ as
$r\to\infty$. By the lower estimate in \eqref{eqn:4.4}, we may choose
$R_C>1$ so large that
\begin{equation}\label{eqn:4.9}
        \log R_C\geq t_0
        \quad\text{and}\quad
        M(r, f_{\omega_k})\geq r^2,
        \qquad r\geq R_C,\quad k\geq 1 .           
\end{equation}
This choice is uniform over all admissible fibers.

Now fix $R\geq R_C$, $j\in\mathbb N_0$, and a $C$-bounded sequence
$\omega$. Let
\[
        y_0=\log R,\qquad x_0=\psi_{j+1}(y_0),
\]
and define recursively, for $m\geq 0$,
\[
        x_{m+1}=\psi_{j+m+2}(x_m),\qquad
        y_{m+1}=\psi_{j+m+2}(y_m).
\]
Moreover, we have
\begin{equation}\label{eqn:4.10}
        x_m=\log M_{\sigma^j\omega}^{m+1}(R),
        \qquad
        y_m=\log M_{\sigma^{j+1}\omega}^{m}(R).  
\end{equation}
Moreover, \eqref{eqn:4.9} gives
\[
        x_0\geq 2y_0,\qquad y_{m+1}\geq 2y_m,
        \qquad m\geq 0 .
\]
In particular, $y_m\geq y_0\geq t_0$ for all $m\geq 0$.

Set
\[
        q_m:=\frac{x_m}{y_m}.
\]
Then $q_0\geq 2$. If $q_m\geq 2$, then applying \eqref{eqn:4.8} with
$t=y_m$ and $s=q_m$ yields
\[
\begin{aligned}
        x_{m+1}
        &=\psi_{j+m+2}(x_m)
          =\psi_{j+m+2}(q_m y_m)                         \\
        &\geq q_m^{1+c_*}\psi_{j+m+2}(y_m)
          =q_m^{1+c_*}y_{m+1}.
\end{aligned}
\]
Hence
\[
        q_{m+1}\geq q_m^{1+c_*}.
\]
By induction,
\[
        q_m\geq q_0^{(1+c_*)^m}\geq 2^{(1+c_*)^m}.
\]
Together with \eqref{eqn:4.10}, this proves \eqref{eqn:4.3}.

Finally, taking $m=n-j-1$ in \eqref{eqn:4.3} gives \eqref{eq:SG} for each fixed
$j\in\mathbb N_0$ as $n\to\infty$. The lower bound in \eqref{eqn:4.3} is
independent every $C$-bounded sequence
$\omega=(\omega_n)_{n= 1}^{\infty}$, the shift $j$, and the initial
radius $R\geq R_C$, which gives the asserted uniformity.
\end{proof}
\bibliographystyle{amsalpha}
  \bibliography{bibfile}
\end{document}